\documentclass[11pt,letterpaper]{amsart}
\usepackage[T1]{fontenc}
\usepackage{lmodern,amsmath,amssymb,amsthm,mathtools}
\usepackage[expansion=false]{microtype}
\usepackage[hmargin=0.92in,vmargin=0.93in,headheight=14pt,headsep=17pt]{geometry}
\usepackage{xcolor}
\definecolor{link}{RGB}{21,76,110}
\usepackage[colorlinks,linkcolor=link,citecolor=link,urlcolor=link]{hyperref}
\newtheorem{theorem}{Theorem}[section]
\newtheorem{lemma}[theorem]{Lemma}
\newtheorem{proposition}[theorem]{Proposition}
\newtheorem{corollary}[theorem]{Corollary}
\theoremstyle{definition}
\newtheorem{definition}[theorem]{Definition}
\theoremstyle{remark}
\newtheorem{remark}[theorem]{Remark}
\newtheorem{example}[theorem]{Example}
\newcommand{\C}{\mathbb C}
\newcommand{\N}{\mathbb N}
\newcommand{\Z}{\mathbb Z}
\newcommand{\F}{\mathbb F}
\newcommand{\bt}{\mathbin{\overline\otimes}}
\newcommand{\TL}{\mathrm{TLJ}}
\newcommand{\TLk}{\mathrm{TL}}
\newcommand{\cH}{\mathcal H}
\newcommand{\cK}{\mathcal K}
\newcommand{\cX}{\mathcal X}
\newcommand{\cW}{\mathcal W}
\newcommand{\cS}{\mathcal S}
\newcommand{\Kh}{\widehat K}
\newcommand{\one}{\mathbf 1}
\newcommand{\Umod}{U^{\mathrm{mod}}}
\newcommand{\Udih}{U^{\mathrm{dih}}}
\DeclareMathOperator{\tr}{tr}
\DeclareMathOperator{\Tr}{Tr}
\DeclareMathOperator{\Ad}{Ad}
\DeclareMathOperator{\End}{End}
\DeclareMathOperator{\Inv}{Inv}
\newcommand{\id}{\mathrm{id}}
\newcommand{\Spec}{\operatorname{Spec}}
\newcommand{\dist}{\operatorname{dist}}
\newcommand{\HS}{\mathrm{HS}}
\newcommand{\arxiv}[1]{\href{https://arxiv.org/abs/#1}{\mbox{arXiv:#1}}}
\numberwithin{equation}{section}
\allowdisplaybreaks
\title[Nonisomorphic Hyperfinite $A_\infty$-subfactors]{Nonisomorphic hyperfinite subfactors\\ with the same Jones index and $A_\infty$ principal graphs}
\author{Dietmar Bisch}
\address[Dietmar Bisch]{Department of Mathematics, Vanderbilt University, Nashville}
\author{Remus Nicoara}
\address[Remus Nicoara]{Department of Mathematics, University of Tennessee, Knoxville}
\subjclass[2020]{Primary 46L37}
\keywords{Subfactors, commuting squares, central sequences, angles, Temperley--Lieb--Jones algebras}
\date{December 28, 2026}
\hypersetup{pdftitle={Nonisomorphic hyperfinite subfactors with the same Jones index and A-infinity principal graphs},pdfauthor={Dietmar Bisch and Remus Nicoara}}
\begin{document}
\begin{abstract}
For every integer $n\geq 5$ we give the first examples of a continuum 
of pairwise stably nonisomorphic irreducible subfactors of the hyperfinite 
$\mathrm{II}_1$ factor with Jones index $n$ and principal graphs $A_\infty$. 
To distinguish these subfactors, we
introduce a new invariant of an inclusion $N\subset M$ of $\mathrm{II}_1$ 
factors, namely the set of angles between the central sequence algebras 
$N' \cap N^\omega$ and $M'\cap M^\omega$ in the ultrapower $M^\omega$. 
Using similar methods, we extend this result beyond integer indices
and construct a continuum of nonisomorphic hyperfinite 
$A_\infty$-subfactors of any index $\lambda\geq 20$.
Our result shows that a subfactor of the hyperfinite $\mathrm{II}_1$ factor 
with Temperley--Lieb--Jones standard invariant is in general not determined 
by its Jones index,
which solves a long-standing open problem in the theory of subfactors.
\end{abstract}
\maketitle
\raggedbottom

\section{Introduction}

Let $N\subset M$ be an inclusion of $\mathrm{II}_1$ factors with finite Jones index $[M:N]$, and let
\[
 N\subset M\subset M_1\subset M_2\subset\cdots
\]
be the tower of $\mathrm{II}_1$ factors obtained by iterating Jones' basic construction \cite{J}. $M_k$ denotes as usual the von Neumann algebra generated by 
$M_{k-1}$ and the Jones projection $e_k$, for $k\geq1$, where $M_0=M$. 
The \emph{standard invariant} of the subfactor $N\subset M$ consists of 
the finite 
dimensional algebras $N'\cap M_k$ and $M'\cap M_k$, $k\geq 0$, the 
higher relative commutants, together with their inclusions, their traces 
and the Jones projections.

A seminal result of Popa \cite{P94,P99} states that an extremal subfactor $N$ of finite index of the hyperfinite $\mathrm{II}_1$ factor $R$ is determined 
(up to an isomorphism of $R$) by its standard invariant, provided that 
the standard invariant is \emph{amenable}. Popa showed that this happens
precisely when the  principal graph $\Gamma$ of $N\subset R$ satisfies 
$\|\Gamma\|^2=[R:N]$. The same identity then also holds for the
other principal graph. The standard invariant is amenable 
if $\Gamma$ is 
finite or if $[R:N]\leq4$, but many families of irreducible, amenable 
and hyperfinite subfactors with infinite principal graphs have been
constructed as well \cite{BH}.

Popa asked in \cite[Problem~5.4.7]{P94} whether every nonamenable standard 
invariant of a subfactor of $R$ is the standard invariant of at least two 
nonisomorphic subfactors of $R$. In \cite[Conjecture~6.3.3]{P23} Popa 
conjectures that this is the case, and suggests that there may even be 
uncountably many such subfactors. The first examples of nonisomorphic,
irreducible subfactors of $R$ with the same standard invariant were found
in \cite{BNP}, where continuous families of such subfactors with 
Jones index $6$ were constructed. In fact, the construction works for 
other indices that are composite integers as well. Further families of 
index $6$ were obtained in \cite{BV}. All these subfactors are so-called
Bisch-Haagerup subfactors, i.e. they are of the form $R^H\subset R\rtimes K$ 
for outer actions of finite groups $H$ and $K$ on $R$ \cite{BH}. Thus they have 
$R$ as an intermediate subfactor, and those in \cite{BNP} are 
distinguished by showing
that actions of suitable groups generated by $H$ and $K$ in the 
outer automorphism group of $R$ yield subfactors with trivial relative
fundamental group. Then, reducing the inclusion $R^H\subset R\rtimes K$ 
by projections with different traces from the subfactor $R^H$, results in a 
continuum of nonisomorphic, irreducible, hyperfinite subfactors with the 
same standard invariant. Note that the higher 
relative commutants of these Bisch-Haagerup subfactors are quite large, as
they encode many group-like symmetries.

The higher relative commutants of a subfactor always contain the Jones 
projections, which entails that every subfactor features the quantum symmetries
defined by the algebra generated by these projections. Thus, the minimal
standard invariants are the ones when the higher relative commutants contain
nothing else, that is,
\[
 N'\cap M_k=\operatorname{Alg}(1,e_1,\ldots,e_k)\qquad\text{for all }k\geq 1.
\]
For $[M:N]\geq4$ this holds precisely when the principal graph of 
$N\subset M$ is $A_\infty$. 
The higher relative commutants are then Temperley--Lieb--Jones algebras, 
and the associated 
standard invariant 
is completely determined by the index. It is called the 
\emph{Temperley--Lieb--Jones} \emph{standard 
invariant} and denoted by $\TL(\delta)$, where 
$\delta=[M:N]^{1/2}$. Since $\|A_\infty\|=2$, it is nonamenable precisely 
when $[M:N]>4$. A subfactor with principal graph $A_\infty$ has no proper 
intermediate subfactors, since $N'\cap M_1$ has dimension two, and the
existence of a proper intermediate subfactor would force it to be at
least three-dimensional \cite{BJ}.
More generally, the Temperley--Lieb--Jones standard invariant has none 
of the additional 
structure that was used in \cite{BNP,BV}. It is therefore natural to 
ask whether any two subfactors of $R$ with principal graph 
$A_\infty$ and the same Jones index greater than $4$ are isomorphic. 

This uniqueness problem has been a long-standing open problem in the
theory of subfactors. It is stated explicitly in \cite[Section~1]{BMPS} 
and \cite[Section~1]{BV}; see also \cite[\S4.2.6]{JMS} and the discussion 
following Theorem~5.4 in \cite{BC}. One difficulty has been a lack
of examples of hyperfinite subfactors with principal graph $A_\infty$ 
and index greater than $4$ (see e.g. \cite[\S4.2.6]{JMS}). Note that it 
is still an open problem for which index values such subfactors exist. 
At integer index, the existence of subfactors of $R$ with principal 
graph $A_\infty$ was proved for index $5$ in \cite[Theorem~5.4]{BC} and 
for every integer index at least $4$ in \cite[Theorem~1.2]{Kit}; see 
also \cite{BN,BNreal} for examples arising from Hadamard matrices. 
The main difficulty, however, has been that no suitable invariant was 
known to tell two such subfactors apart, since they have the same standard 
invariant. It was suggested in \cite{BC} that one-parameter families of 
commuting squares may give many nonisomorphic subfactors with principal 
graph $A_\infty$ and the same index. To prove this, one has to recover the 
parameter from the subfactor.

Bisch proposed in \cite{Bi19} to consider central sequences for the 
ambient II$_1$ factor $M$, that are contained in the subfactor $N$, 
as an analytic invariant complementing the standard invariant for 
the subfactor $N \subset M$. It follows from \cite{Bi, Bi2} that the 
relative central sequence algebra $M' \cap N^\omega$ (see below) is always 
a II$_1$ von Neumann algebra when the hyperfinite subfactor is constructed 
from a commuting square as for instance in \cite{BC}. Bisch constructed
in \cite{Bi19} irreducible, hyperfinite subfactors with integer index,
the smallest being $6$,
that have trivial relative central sequence algebra, hence cannot be
commuting square subfactors. The earliest example is in fact due to Jones
and recorded in \cite[p. 211]{Bi94}. Tensoring such a subfactor with a copy of
the hyperfinite II$_1$ factor gives a nonisomorphic hyperfinite subfactor
with the same standard invariant. They are distinguished by the associated
relative central sequence algebras.

In this paper, we use central sequences to define a new invariant for
subfactors. We show that uniqueness of $A_\infty$-subfactors fails at
every index
\[
 \lambda\in\mathcal I=[20,\infty)\cup\{5,6,\ldots,19\}.
\]
At each such index we construct a {\it continuum} of pairwise stably
nonisomorphic subfactors of $R$ with principal graph $A_\infty$ and
distinguish them by their smallest central sequence angles.

We also obtain the first examples of hyperfinite subfactors $N \subset M$
with $A_\infty$ principal graphs and trivial relative central sequence
algebra $M' \cap N^\omega$ (see Corollary 1.2). These provide counterexamples
to Popa's conjecture that every hyperfinite subfactor with principal graph
$A_\infty$ is ufc-amenable \cite[Definition~5.7 and Conjecture~6.2.2]{P23}
as they fail the asymptotic bicentralizer property \cite[Theorem 5.8]{P23}. 


\subsection*{Central sequence angles}
Fix a free ultrafilter $\omega$ on $\N$. For a $\mathrm{II}_1$ factor $M$ we denote by $M^\omega$ its ultrapower and by $M_\omega=M'\cap M^\omega$ its central sequence algebra. If $N\subset M$ is a subfactor, then $N^\omega\subset M^\omega$, so that $N_\omega=N'\cap N^\omega$ and $M_\omega$ are both von Neumann subalgebras of $M^\omega$. Their intersection $N_\omega\cap M_\omega=M'\cap N^\omega$ consists of the central sequences of $N$ which are also central in $M$. This algebra has been studied in \cite{Bi,Bi2,Bu,Kaw,P10,P23}. We consider here the relative position of $N_\omega$ and $M_\omega$ in $M^\omega$, that is, how well a central sequence of $N$ can be approximated by central sequences of $M$. This is measured by the set
\[
 \Theta_\omega(N\subset M)
\]
of angles between the von Neumann algebras $N_\omega$ and $M_\omega$, in the sense of Sano and Watatani \cite{SW}. We call them the \emph{central sequence angles} of $N\subset M$, and we denote the smallest one by $\theta_\omega(N\subset M)$. The precise definitions are given in Section~\ref{angles}. For instance, if $M'\cap N^\omega=\C$ and $N_\omega\neq\C$, then
\[
 \sin\theta_\omega(N\subset M)=\inf\big\{\dist_2(x,M_\omega):x\in N_\omega,\ \tr(x)=0,\ \|x\|_2=1\big\},
\]
where $\dist_2$ denotes the distance in the norm $\|x\|_2=\tr(x^*x)^{1/2}$. The central sequence angles are invariants of $N\subset M$ under stable isomorphism (Proposition~\ref{stable}).

\begin{theorem}\label{main}
For every integer $n\geq 5$ there is an $\varepsilon_n>0$ such that for each $0<\beta<\varepsilon_n$ there is an irreducible subfactor $N_\beta\subset R$ of index $n$ with principal graph $A_\infty$ satisfying
\[
 \sin^2\theta_\omega(N_\beta\subset R)=\beta
\]
for every free ultrafilter $\omega$. The same formula holds for $N_\beta\bt Q\subset R\bt Q$, where $Q$ is any $\mathrm{II}_1$ factor. In particular, the subfactors $N_\beta\subset R$, $0<\beta<\varepsilon_n$, are pairwise stably nonisomorphic, and they remain so after tensoring by $Q$.
\end{theorem}

Thus the smallest central sequence angle distinguishes a continuum of subfactors with the standard invariant $\TL(\sqrt n)$. The proof also determines the relative central sequence algebra of these subfactors.

\begin{corollary}\label{split}
Let $N_\beta\subset R$, $0<\beta<\varepsilon_n$, be the subfactors of Theorem~\ref{main}.
\begin{enumerate}
\item We have $R'\cap N_\beta^\omega=\C$. In particular, $N_\beta\subset R$ is not isomorphic to $N_\beta\bt R\subset R\bt R$.
\item The subfactors $N_\beta\bt R\subset R\bt R$, $0<\beta<\varepsilon_n$, of the hyperfinite $\mathrm{II}_1$ factor are pairwise stably nonisomorphic. They have index $n$, principal graph $A_\infty$ and relative central sequence algebra $1\otimes R_\omega$.
\end{enumerate}
\end{corollary}

By Popa's theorem, an extremal subfactor $N\subset R$ of finite index with amenable standard invariant is isomorphic to $N\bt R\subset R\bt R$, since the two inclusions have the same standard invariant. Corollary~\ref{split} shows that this fails for the subfactors $N_\beta\subset R$, and that there is a continuum of nonisomorphic subfactors of either kind.

In Section 9, we extend our results to arbitrary Jones indices 
$\lambda\geq20$ using central sequence angles and the recent
work of Wan and Wu \cite{WW}. In particular, we prove in 
Theorem~\ref{real-theorem} 
the existence of a continuum of nonisomorphic, hyperfinite subfactors
with principal graphs $A_\infty$ for every real 
index $\lambda\geq20$, thus extending both Theorem~\ref{main} and 
Corollary~\ref{split}. As the angle estimates become a lot more intricate
for the construction of subfactors at general indices, we decided for the 
sake of clarity to treat the integer index case separately.

At integer index we can prescribe more than one angle by varying the parameters of the construction. In a suitable interval any nonempty compact set occurs as the set of central sequence angles, with no smaller angles.

\begin{theorem}\label{compact}
Let $n\geq 5$, let $0<\alpha\leq 2\varepsilon_n/3$ and set $\theta_-=\arcsin\sqrt \alpha$ and $\theta_+=\arcsin\sqrt{3\alpha/2}$.
For every nonempty compact set $K\subset[\theta_-,\theta_+)$ there is an irreducible subfactor $N_K\subset R$ of index $n$ with principal graph $A_\infty$ such that
\[
 \Theta_\omega(N_K\subset R)\cap[0,\theta_+)=K
\]
for every free ultrafilter $\omega$. This equality also holds after tensoring by any $\mathrm{II}_1$ factor.
\end{theorem}

Our construction also applies to subfactors with intermediate subfactors. For a chain $N=P_0\subset P_1\subset\cdots\subset P_b=M$ of subfactors, the Jones projections of $N\subset M$ and of the intermediate subfactors generate subalgebras of the higher relative commutants of $N\subset M$. These are quotients of the Fuss--Catalan algebras of \cite{BJ,La} with parameters $[P_i:P_{i-1}]^{1/2}$, $1\leq i\leq b$. We say that $N\subset M$ has \emph{Fuss--Catalan standard invariant} with these parameters if these subalgebras are equal to the higher relative commutants and are isomorphic to the Fuss--Catalan algebras.

\begin{theorem}\label{fc}
Let $b\geq2$, let $n_1,\ldots,n_b\geq5$ be integers and $n=n_1\cdots n_b$. For every $0<\beta<\varepsilon_n$ there is a chain of hyperfinite $\mathrm{II}_1$ factors
\[
 N=P_0\subset P_1\subset\cdots\subset P_b=M,\qquad [P_i:P_{i-1}]=n_i,
\]
such that $N\subset M$ is irreducible, has Fuss--Catalan standard invariant with parameters $\sqrt{n_1},\ldots,\sqrt{n_b}$, and satisfies
\[
 \sin^2\theta_\omega(N\subset M)=\beta
\]
for every free ultrafilter $\omega$. The same formula holds after tensoring with any $\mathrm{II}_1$ factor. In particular, for each such list $n_1,\ldots,n_b$ we obtain a continuum of pairwise stably nonisomorphic inclusions with the same standard invariant.
\end{theorem}

\subsection*{The construction}
The subfactors of Theorems~\ref{main}, \ref{compact} and~\ref{fc} are limits of towers of commuting squares of finite dimensional algebras. They are not obtained by iterating the basic construction of a single commuting square. In that classical situation the Jones projections of the vertical basic constructions lie in $N$ and eventually commute with every element of any given finite dimensional algebra in the tower defining $M$. They give a nonscalar element of $M'\cap N^\omega$ (\cite{Bi, Bi2}). In order to control the position of $N_\omega$ relative to $M_\omega$, we let the commuting square change from one row of the tower to the next. We now describe the construction in detail.

Throughout the paper $n\geq5$ is a fixed integer and $D$ denotes an abelian von Neumann algebra of dimension $n$. We denote its minimal projections by $q_1,\ldots,q_n$ and we use the trace on $D$ with $\tr(q_i)=1/n$. Thus $D\cong\C^n$ is the algebra of functions on the set $\{1,\ldots,n\}$. We call the elements of this set \emph{points}, so that $q_i$ is the characteristic function of the point $i$.

Let $A$ be a full matrix algebra. A \emph{magic unitary} over $A$ is a matrix $U=(U_{ab})_{a,b=1}^n$ of projections $U_{ab}\in A$, with rows and columns indexed by the points, such that the entries of each row and of each column add up to $1$. A magic unitary $U$ over $A$ defines a unital trace preserving $*$-homomorphism
\begin{equation}\label{alpha-intro}
 \alpha_U\colon D\to D\otimes A,\qquad \alpha_U(q_i)=\sum_{b=1}^n q_b\otimes U_{bi}.
\end{equation}
Now let $A_1,A_2,\ldots$ be full matrix algebras different from $\C$ and let $U_j$ be a magic unitary over $A_j$, for each $j\geq1$. Put $R_0=\C$ and $R_j=A_1\otimes\cdots\otimes A_j$. We consider the tower of commuting squares
\begin{equation}\label{tower}
 \begin{array}{ccc}
 R_{j-1}&\subset&D\otimes R_{j-1}\\[1pt]
 \cap&&\cap\\[1pt]
 R_j&\subset&D\otimes R_j
 \end{array}
 \qquad\qquad j=1,2,\ldots
\end{equation}
The horizontal inclusions are $x\mapsto1\otimes x$. The inclusion $R_{j-1}\subset R_j=R_{j-1}\otimes A_j$ is $x\mapsto x\otimes1$, and the inclusion of $D\otimes R_{j-1}$ in $D\otimes R_j=D\otimes R_{j-1}\otimes A_j$ is given by $\alpha_{U_j}$, that is,
\[
 q_i\otimes x\longmapsto\sum_{b=1}^nq_b\otimes x\otimes(U_j)_{bi},\qquad x\in R_{j-1}.
\]
Let $N$ and $M$ be the weak closures of $\bigcup_jR_j$ and $\bigcup_j D\otimes R_j$ in the representation given by the trace. Then $N\cong R$, and $N\subset M$ is a subfactor of index $n$ whenever $M$ is a factor. The inclusion $N\subset M$ is completely determined by the sequence of magic unitaries $(U_j)_{j\geq1}$.

The algebra $A_j$ is the $j$th tensor factor of $N$. Hence every bounded sequence $(x_j)$ with $x_j\in A_j$ is a central sequence of $N$. How far such a sequence is from $M_\omega$ can be computed as follows. Let $p_i\in M$ be the image of $q_i\in D=D\otimes R_0$. We show in Section~\ref{construction} that for every $x\in N_\omega$,
\begin{equation}\label{intro-distance}
 \dist_2(x,M_\omega)^2=\frac12\sum_{i=1}^n\|[p_i,x]\|_2^2 .
\end{equation}
The formula for the angle in Theorem~\ref{main} therefore amounts to the inequality
\begin{equation}\label{intro-estimate}
 \frac12\sum_{i=1}^n\|[p_i,x]\|_2^2\ \geq\ \beta\|x\|_2^2\qquad\text{for all }x\in N_\omega\text{ with }\tr(x)=0,
\end{equation}
together with the fact that the constant $\beta$ is optimal. We use two families of magic unitaries, which we now define.

For disjoint subsets $S,S'$ of $\{1,\ldots,n\}$ and magic unitaries $V=(V_{ab})_{a,b\in S}$ and $V'=(V'_{ab})_{a,b\in S'}$ over $A$, indexed by the points of $S$ and of $S'$, we denote by
\[
 V_S\oplus V'_{S'}\oplus I
\]
the magic unitary $U$ over $A$ with $U_{ab}=V_{ab}$ for $a,b\in S$, $U_{ab}=V'_{ab}$ for $a,b\in S'$, $U_{aa}=1$ for $a\notin S\cup S'$, and $U_{ab}=0$ otherwise. The homomorphism $\alpha_U$ then satisfies $\alpha_U(q_i)=q_i\otimes1$ for $i\notin S\cup S'$. A matrix indexed by $\{1,\ldots,m\}$ is regarded as a matrix indexed by a set $S$ with $m$ points by means of the increasing bijection. If $w\in A$ is a unitary with $w^m=1$, its spectral projections form the $m\times m$ magic unitary
\begin{equation}\label{cyclic}
 U(w)=\big(U(w)_{kl}\big)_{k,l=1}^m,\qquad U(w)_{kl}=\frac1m\sum_{r=0}^{m-1}e^{2\pi ir(k-l)/m}\,w^r.
\end{equation}
Indeed, $U(w)_{kl}$ is the spectral projection of $w$ for the eigenvalue $e^{2\pi i(l-k)/m}$. For $m=2$ and a self-adjoint unitary $v$ we get
\[
 U(v)=\frac12\begin{pmatrix}1+v&1-v\\1-v&1+v\end{pmatrix}.
\]

\emph{The dihedral magic unitaries} are defined over $A=M_2(\C)$ and depend on an angle $0\leq\varphi\leq\pi/2$. Let
\[
 Z=\begin{pmatrix}1&0\\0&-1\end{pmatrix},\qquad
 X=\begin{pmatrix}0&1\\1&0\end{pmatrix},\qquad
 v_\pm=\cos(\varphi/2)Z\pm\sin(\varphi/2)X,
\]
and put
\begin{equation}\label{UII-intro}
 \Udih_\varphi=U(v_+)_{\{1,3\}}\oplus U(v_-)_{\{4,5\}}\oplus I .
\end{equation}
The matrices $v_+$ and $v_-$ are self-adjoint unitaries, and their product $v_+v_-$ is the rotation matrix of angle $\varphi$. Thus they define a representation of the infinite dihedral group $\Z_2*\Z_2$ on $\C^2$. If $U_j=\Udih_\varphi$, then the element $Z_j=Z\in A_j$ of $N$ satisfies
\[
 \frac12\sum_{i=1}^n\|[p_i,Z_j]\|_2^2=\beta\,\|Z_j\|_2^2,\qquad\text{where }\beta=\frac{2(1-\cos\varphi)}{n}.
\]
Hence, if $\Udih_\varphi$ is used in infinitely many rows of \eqref{tower}, the elements $Z_j$ form a central sequence of $N$ for which equality holds in \eqref{intro-estimate}.

The difficulty is to prove \eqref{intro-estimate} for all central sequences of $N$, since these may involve arbitrarily many tensor factors $A_j$. With dihedral magic unitaries alone the inequality fails. If $U_j$ and $U_{j+1}$ are both of the form \eqref{UII-intro}, then the trace-zero unitary $Y\otimes Y\in A_j\otimes A_{j+1}$ commutes with every $p_i$, where $Y=iXZ$. The reason is that conjugation by $Y$ exchanges the two spectral projections of $v_+$ and those of $v_-$. On the entries of $\Udih_\varphi$ it therefore acts as the permutation
\[
 \sigma=(1\,3)(4\,5)
\]
of the points, and the permutations coming from the two rows cancel (Section~\ref{last}).

\emph{The modular magic unitaries} are used to prevent this cancellation. They are defined in the same way from representations of the modular group $\mathrm{PSL}_2(\Z)=\Z_2*\Z_3$. Let $p\geq5$ be a prime, let $s$ and $t$ be the images in $\mathrm{PSL}_2(\F_p)$ of the generators $\left(\begin{smallmatrix}0&-1\\1&0\end{smallmatrix}\right)$ and $\left(\begin{smallmatrix}0&-1\\1&1\end{smallmatrix}\right)$ of $\mathrm{PSL}_2(\Z)$, which have orders $2$ and $3$, and let $\pi_p$ be the irreducible representation of $\mathrm{PSL}_2(\F_p)$ on the $p$-dimensional space of functions with zero sum on the projective line over $\F_p$. Over $A=M_p(\C)$ put
\begin{equation}\label{UI-intro}
 \Umod_p=U(\pi_p(s))_{\{1,2\}}\oplus U(\pi_p(t))_{\{3,4,5\}}\oplus I .
\end{equation}
For $n=5$ we use in the successive rows of \eqref{tower} the magic unitaries
\[
 \Umod_{p_1},\ \Udih_{\varphi_1},\ \Umod_{p_2},\ \Udih_{\varphi_2},\ \ldots,
\]
where the primes $p_m$ increase sufficiently fast. For $n>5$ we use the same magic unitaries with the points $1,\ldots,5$ replaced by $\ell,\ldots,\ell+4$, where $\ell$ runs through $1,\ldots,n-4$ repeatedly.

The magic unitaries $\Umod_p$ have two properties. First, the groups $\mathrm{PSL}_2(\F_p)$ have a spectral gap with respect to the generators $s,t$ which is uniform in $p$. Moreover, the pair $\{1,3\}$ in \eqref{UII-intro} meets both the pair $\{1,2\}$ and the triple $\{3,4,5\}$ in \eqref{UI-intro}, so that $\sigma$ does not preserve these two sets. This leads to an estimate which excludes the cancellation described above and which does not depend on the preceding rows, provided that $p$ is large compared with the dimension of the algebra $R_{j-1}$ of the preceding row (Section~\ref{exp}). Second, in the limit $p\to\infty$ the magic unitaries $\Umod_p$ and the permutation $\sigma$ topologically generate, in the sense of \cite{BCF}, the quantum permutation group $S_5^+$ of the five points. This follows from the maximality of $S_5$ in $S_5^+$ \cite{Ban}, and it implies that the higher relative commutants of $N\subset M$ are the 
Temperley--Lieb--Jones algebras (Section~\ref{tower-section}).

Wan and Wu \cite{WW} constructed irreducible subfactors of $R$ at every index at least $16$
using approximately commuting squares. For $\lambda\geq20$ we start with their graph at index
$\lambda-4$ and add four leaves at each row vertex, raising the index to $\lambda$.
We insert pairs of modular and dihedral magic unitaries acting on these four leaves and
one original leaf at a time. Each of the five leaves has conditional weight $1/\lambda$.
The difficulty is to show that the value $\beta=2(1-\cos\varphi)/\lambda$ given by the
dihedral steps is still optimal when the intervening squares commute only approximately.

\subsection*{Organization}
In Section~\ref{angles} we define the central sequence angles and prove that they are invariants of stable isomorphism. Section~\ref{construction} contains the construction of $N\subset M$ from a sequence of magic unitaries and the proof of \eqref{intro-distance}. The dihedral and the modular magic unitaries are studied in Sections~\ref{last} and~\ref{exp}. In Section~\ref{tower-section} we compute the standard invariant. Theorems~\ref{main} and~\ref{compact} and Corollary~\ref{split} are proved in Section~\ref{finish}, and Theorem~\ref{fc} in Section~\ref{chains}. In Section~\ref{realindices} we extend our results to arbitrary
Jones indices $\ge 20$ and prove Theorem~\ref{real-theorem}.

\subsection*{Use of artificial intelligence}
The idea of using central sequence algebras and the angles between the central sequence algebras $N_\omega$ and $M_\omega$ as an invariant of a subfactor $N\subset M$ is due to the authors. So is the idea of constructing subfactors with different angles as limits of towers of commuting squares in which the commuting square changes from row to row and the matrix algebras increase in size. OpenAI's ChatGPT was used to develop the precise estimates which are needed to compute the angle and thus to distinguish the subfactors. Anthropic's Claude was used to revise the exposition. The authors take responsibility for the content of the paper.

\section{Central sequence angles}\label{angles}

We use normalized traces, denoted by $\tr$, and trace preserving conditional expectations. For a finite von Neumann algebra $P$ with a fixed faithful normal tracial state we write $\|x\|_2=\tr(x^*x)^{1/2}$, we denote by $L^2(P)$ the completion of $P$ in this norm and we put $L^2_0(P)=L^2(P)\ominus\C 1$. Let $\omega$ be a free ultrafilter on $\N$. The ultrapower of $P$ is
\[
 P^\omega=\ell^\infty(\N,P)/\{(x_j):\lim_{j\to\omega}\|x_j\|_2=0\},
\]
with the trace $\tr((x_j)_\omega)=\lim_{j\to\omega}\tr(x_j)$. We identify $P$ with the constant sequences in $P^\omega$ and put $P_\omega=P'\cap P^\omega$.

\subsection*{The angle operator}
Let $N\subset M$ be an inclusion of $\mathrm{II}_1$ factors. Then $N^\omega\subset M^\omega$, and $N_\omega=N'\cap N^\omega$ and $M_\omega=M'\cap M^\omega$ are von Neumann subalgebras of $N'\cap M^\omega$. Their intersection is
\[
 N_\omega\cap M_\omega=M'\cap N^\omega .
\]
For a von Neumann subalgebra $P$ of $M^\omega$ we denote by $e_P$ the orthogonal projection of $L^2(M^\omega)$ onto $L^2(P)$. Its restriction to $M^\omega$ is the conditional expectation $E_P$. The relative position of $N_\omega$ and $M_\omega$ is described by the operator
\begin{equation}\label{angle-op}
 T=\big(I-e_{N_\omega} e_{M_\omega}\big)\big|_{L^2(N_\omega)}
\end{equation}
on $L^2(N_\omega)$, which we call the \emph{angle operator} of $N\subset M$.

\begin{lemma}\label{kernel}
The operator $T$ is a positive contraction. For $x\in L^2(N_\omega)$ we have
\begin{equation}\label{T-dist}
 \langle Tx,x\rangle=\|x-e_{M_\omega}x\|_2^2=\dist_2\big(x,L^2(M_\omega)\big)^2,
\end{equation}
and the kernel of $T$ is $L^2(M'\cap N^\omega)$.
\end{lemma}

\begin{proof}
On $L^2(N_\omega)$ the operator $I-T$ is the compression of $e_{M_\omega}$, which gives the first two assertions. By \eqref{T-dist} the kernel of $T$ is $L^2(N_\omega)\cap L^2(M_\omega)$, and this space contains $L^2(N_\omega\cap M_\omega)$. For the converse inclusion, recall that $(e_{N_\omega} e_{M_\omega} e_{N_\omega})^m$ converges strongly, as $m\to\infty$, to the projection onto $L^2(N_\omega)\cap L^2(M_\omega)$. For $x\in N_\omega$ the elements $(E_{N_\omega}E_{M_\omega})^m(x)$ are bounded in operator norm by $\|x\|$. Their limit in $L^2$ therefore belongs to $M^\omega$. It is fixed by $E_{N_\omega}$ and by $E_{M_\omega}$, hence it belongs to $N_\omega\cap M_\omega$. Since $N_\omega$ is dense in $L^2(N_\omega)$, the projection onto $L^2(N_\omega)\cap L^2(M_\omega)$ has its range in $L^2(N_\omega\cap M_\omega)$.
\end{proof}

By Lemma~\ref{kernel} the subspace
\[
 \cK=L^2(N_\omega)\ominus L^2(M'\cap N^\omega)
\]
is invariant under $T$, and $T|_\cK$ is injective.

\begin{definition}\label{def-angles}
Let $N\subset M$ be an inclusion of $\mathrm{II}_1$ factors. The set of \emph{central sequence angles} of $N\subset M$ is
\[
 \Theta_\omega(N\subset M)=\big\{\theta\in[0,\pi/2):\ \sin^2\theta\in\Spec\big(T|_{\cK}\big)\big\}.
\]
If $N_\omega$ is not contained in $M_\omega$, that is, if $\cK\neq0$, the \emph{smallest central sequence angle} $\theta_\omega(N\subset M)\in[0,\pi/2]$ is defined by
\[
 \sin^2\theta_\omega(N\subset M)=\min\Spec\big(T|_{\cK}\big).
\]
\end{definition}

By the description of two subspaces of a Hilbert space in \cite{Ha}, the set $\Theta_\omega(N\subset M)$ consists of the angles smaller than $\pi/2$ between the subalgebras $N_\omega$ and $M_\omega$ of $M^\omega$ in the sense of Sano and Watatani \cite[Definition~2.1 and Section~3]{SW}. We do not consider the angle $\pi/2$, for which a convention is used in \cite{SW}. Since
\[
 \big(e_{N_\omega}e_{M_\omega}-e_{N_\omega\cap M_\omega}\big)\big(e_{N_\omega}e_{M_\omega}-e_{N_\omega\cap M_\omega}\big)^*=e_{N_\omega}e_{M_\omega}e_{N_\omega}-e_{N_\omega\cap M_\omega},
\]
we have $\cos\theta_\omega(N\subset M)=\|e_{N_\omega}e_{M_\omega}-e_{N_\omega\cap M_\omega}\|$. We shall use the following consequences of Lemma~\ref{kernel}. If $M'\cap N^\omega=\C$ and $N_\omega\neq\C$, then $\cK=L^2_0(N_\omega)$ and, by \eqref{T-dist},
\begin{equation}\label{smallest}
 \sin^2\theta_\omega(N\subset M)=\inf\big\{\|x-E_{M_\omega}(x)\|_2^2:\ x\in N_\omega,\ \tr(x)=0,\ \|x\|_2=1\big\}.
\end{equation}
Conversely, if $T\geq aI$ on $L^2_0(N_\omega)$ for some $a>0$, then $M'\cap N^\omega=\C$.

\subsection*{Invariance}
An isomorphism of inclusions of $\mathrm{II}_1$ factors preserves the traces. It induces an isomorphism of the ultrapowers which carries the central sequence algebras onto each other, and therefore it preserves the central sequence angles. Recall that two subfactors are \emph{stably isomorphic} if one is isomorphic to an amplification of the other.

\begin{proposition}\label{stable}
For inclusions $N\subset M$ of $\mathrm{II}_1$ factors, the set $\Theta_\omega(N\subset M)$ and the angle $\theta_\omega(N\subset M)$ are invariants of stable isomorphism.
\end{proposition}

\begin{proof}
Let $p\in N$ be a nonzero projection and identify $(pMp)^\omega$ with $pM^\omega p$. Since $N$ is a factor, the map $x\mapsto xp$ is an isomorphism of $N'\cap M^\omega$ onto $(pNp)'\cap(pMp)^\omega$. For $x\in N'\cap M^\omega$ the element $E_N(x)$ is a scalar, hence $\tr(xp)=\tr(x)\tr(p)$. Thus the isomorphism preserves the normalized traces. It carries $N_\omega=N'\cap N^\omega$ onto $(pNp)_\omega$. Applying the same statement to the factor $M$ in place of $N$, we see that it carries $M_\omega$ onto $(pMp)_\omega$.

The algebras $N_\omega$ and $M_\omega$ are both contained in $N'\cap M^\omega$, and the angle operator \eqref{angle-op} is determined by their position in this algebra and by its trace. It follows that the angle operators of $pNp\subset pMp$ and of $N\subset M$ are unitarily equivalent. Applying this first to a matrix unit in a matrix amplification of $N\subset M$ and then to an arbitrary nonzero projection proves the proposition.
\end{proof}

\section{Subfactors associated with sequences of magic unitaries}\label{construction}

\subsection*{Magic unitaries}
Recall from the introduction that $n\geq5$ is a fixed integer and that $D\cong\C^n$ is an abelian von Neumann algebra with minimal projections $q_1,\ldots,q_n$ and with the trace $\tr(q_i)=1/n$. The indices $1,\ldots,n$ are called points. Let $H=\ell^2(\{1,\ldots,n\})$, with its standard orthonormal basis $\delta_1,\ldots,\delta_n$. All matrix algebras are full matrix algebras over $\C$.

\begin{definition}\label{def-magic}
Let $A$ be a matrix algebra. A \emph{magic unitary} over $A$ is a matrix $U=(U_{ab})_{a,b=1}^n$ of projections in $A$ such that
\[
 \sum_{b=1}^nU_{ab}=1=\sum_{b=1}^nU_{ba}\qquad\text{for every }a.
\]
\end{definition}

Projections which add up to $1$ are mutually orthogonal. Hence $U_{ab}U_{ac}=\delta_{bc}U_{ab}$ and $U_{ba}U_{ca}=\delta_{bc}U_{ba}$ for all $a,b,c$. We refer to these identities and to those of Definition~\ref{def-magic} as the row relations and the column relations. If $W$ is a magic unitary over a matrix algebra $R_*$ and $U$ is a magic unitary over $A$, we denote by $UW$ the matrix over $R_*\otimes A$ with entries
\begin{equation}\label{product}
 (UW)_{ai}=\sum_{b=1}^nW_{bi}\otimes U_{ab}.
\end{equation}
It is again a magic unitary. Indeed, $(UW)_{ai}$ is a sum of mutually orthogonal projections by the row relations of $U$, and the entries of each row and each column of $UW$ add up to $1$.

We shall use the notation $V_S\oplus V'_{S'}\oplus I$ and the magic unitaries $U(w)$ of \eqref{cyclic}, which were defined in the introduction. Note that for a unitary $w$ with $w^m=1$,
\begin{equation}\label{cyclic-diagonal}
 U(w)_{kl}=\sum_{r=0}^{m-1}f_r(k)\overline{f_r(l)}\,w^r,\qquad f_r(k)=m^{-1/2}e^{2\pi irk/m},
\end{equation}
where $f_0,\ldots,f_{m-1}$ is an orthonormal basis of $\C^m$.

\subsection*{The inclusion $N\subset M$}
Let $A_j$, $j\geq 1$, be matrix algebras different from $\C$ and let $U_j$ be a magic unitary over $A_j$. Put $R_0=\C$ and $R_j=R_{j-1}\otimes A_j=A_1\otimes\cdots\otimes A_j$. Consider the diagram
\begin{equation}\label{grid}
 \begin{array}{ccc}
 R_0=\C&\subset&D\\
 \cap&&\cap\\
 R_1=A_1&\subset&D\otimes A_1\\
 \cap&&\cap\\
 R_2=A_1\otimes A_2&\subset&D\otimes A_1\otimes A_2\\
 \cap&&\cap\\[-2pt]
 \vdots&&\vdots
 \end{array}
\end{equation}
in which the horizontal inclusions are $x\mapsto 1\otimes x$, the inclusions in the first column are $x\mapsto x\otimes 1$, and the inclusion of $D\otimes R_{j-1}$ in $D\otimes R_j=D\otimes R_{j-1}\otimes A_j$ is
\begin{equation}\label{embedding}
 q_i\otimes x\longmapsto\sum_{b=1}^n q_b\otimes x\otimes (U_j)_{bi},\qquad x\in R_{j-1}.
\end{equation}
We use the trace $\tr\otimes\tr$ on $D\otimes R_j$. By the row relations, \eqref{embedding} is a unital $*$-homomorphism. It maps $1\otimes x$ to $1\otimes x\otimes1$, so that the diagram commutes, and it preserves the trace by the column relations. Moreover, the expectation onto $R_j$ of the right hand side of \eqref{embedding} is $n^{-1}x\otimes 1$, again by the column relations. Hence
\[
 E_{R_j}(y)=E_{R_{j-1}}(y)\qquad\text{for }y\in D\otimes R_{j-1},
\]
which means that each square in \eqref{grid} is a commuting square. Multiplying the right hand side of \eqref{embedding} for $x=1$ on the right by $1\otimes 1\otimes (U_j)_{bi}$ and summing over $i$ gives $q_b\otimes 1\otimes 1$. Therefore
\begin{equation}\label{nondegenerate}
 D\otimes R_j=\operatorname{span}\,(D\otimes R_{j-1})R_j ,
\end{equation}
that is, the commuting squares are nondegenerate.

Let $N$ and $M$ be the weak closures of $\bigcup_jR_j$ and of $\bigcup_j D\otimes R_j$ in the representation given by the trace. Then $N$ is the hyperfinite $\mathrm{II}_1$ factor and $M$ is a hyperfinite finite von Neumann algebra. Since the squares in \eqref{grid} are commuting squares, the restriction of $E_N$ to $D\otimes R_j$ is $E_{R_j}$.

Let $p_i$ be the image in $M$ of the projection $q_i$ in the initial algebra $D=D\otimes R_0$. Iterating \eqref{embedding} we get, in $D\otimes R_j$,
\begin{equation}\label{coordinates}
 p_i=\sum_{b=1}^n q_b\otimes (W_j)_{bi},\qquad
 W_j=U_jU_{j-1}\cdots U_1,
\end{equation}
where the product is formed as in \eqref{product}, with the entries of $U_h$ in the $h$th tensor factor of $R_j$, for $1\leq h\leq j$. Thus $W_j$ is a magic unitary over $R_j$. By \eqref{nondegenerate} we have $D\otimes R_j=\sum_i p_i R_j$, and $E_{R_j}(p_i)=1/n$ by \eqref{coordinates}. It follows that the elements $m_i=\sqrt n\,p_i$, $1\leq i\leq n$, form an orthonormal basis of $D\otimes R_j$ over $R_j$ for every $j$. Passing to the limit we obtain
\begin{equation}\label{basis}
 E_N(m_i^*m_k)=\delta_{ik}1,\qquad
 y=\sum_{i=1}^n m_iE_N(m_i^*y)\quad\text{for }y\in M.
\end{equation}
In particular, $[M:N]=n$ if $M$ is a factor.

\subsection*{The operator $\Delta$}
The next lemma reduces the computation of the angle operator $T$ of \eqref{angle-op} to that of an operator on $L^2(N)$. For a magic unitary $W$ over a matrix algebra $R_*$ we define an operator on $L^2(R_*)$ by
\begin{equation}\label{LW}
 L_W(x)=\frac1n\sum_{a,i=1}^nW_{ai}\,x\,W_{ai},\qquad \Delta_W=I-L_W .
\end{equation}

\begin{lemma}\label{compression}
For $x\in N$ put
\[
 L(x)=\sum_{i=1}^n E_N(p_i x p_i),\qquad \Delta=I-L.
\]
\begin{enumerate}
\item The operator $\Delta$ extends to a positive contraction on $L^2(N)$, and
\begin{equation}\label{commutator}
 \langle\Delta x,x\rangle=\frac12\sum_{i=1}^n\|[p_i,x]\|_2^2 ,\qquad x\in N.
\end{equation}
\item For every $j\geq0$ the subspace $L^2(R_j)$ reduces $L$, and the restriction of $L$ to $L^2(R_j)$ is $L_{W_j}$.
\item If $x=(x_j)_\omega\in N_\omega$, then $E_{M_\omega}(x)=\sum_i p_ixp_i$ and $Tx=(\Delta x_j)_\omega$. Consequently,
\[
 \dist_2(x,M_\omega)^2=\langle Tx,x\rangle=\frac12\sum_{i=1}^n\|[p_i,x]\|_2^2.
\]
\end{enumerate}
\end{lemma}

\begin{proof}
(1) Since $\sum_ip_i=1$, the map $\Phi(x)=\sum_i p_i x p_i$ is the orthogonal projection of $L^2(M)$ onto the subspace of vectors commuting with all the $p_i$. The operator $L$ is the compression of $\Phi$ to $L^2(N)$. Hence $L$ and $\Delta$ are positive contractions, and both sides of \eqref{commutator} are equal to $\sum_{i\neq k}\|p_i x p_k\|_2^2$.

(2) For $x\in R_j$ we have $p_ixp_i=\sum_bq_b\otimes(W_j)_{bi}x(W_j)_{bi}$ by \eqref{coordinates}, and $E_N$ restricted to $D\otimes R_j$ is $E_{R_j}$. This gives $L(x)=L_{W_j}(x)$. In particular $L$ maps $L^2(R_j)$ into itself, and since $L$ is self-adjoint, $L^2(R_j)$ reduces $L$.

(3) We use the same formula for $\Phi$ on $M^\omega$ and claim that on $N'\cap M^\omega$ the map $\Phi$ is the conditional expectation onto $M_\omega$. Let $x\in N'\cap M^\omega$ and $y\in M$. By \eqref{basis} and since $x$ commutes with $N$,
\begin{align*}
 n\, y\,\Phi(x)
 &=\sum_i y m_i x m_i^*
   =\sum_{i,k} m_k E_N(m_k^*y m_i)x m_i^*\\
 &=\sum_k m_k x\Big(\sum_i E_N(m_k^*y m_i)m_i^*\Big)
   =\sum_k m_k x m_k^*y=n\,\Phi(x)\,y .
\end{align*}
Thus $\Phi(x)\in M_\omega$. Since $\Phi$ is an orthogonal projection whose range contains $M_\omega$, this proves the claim. Similarly, $E_{N^\omega}$ maps $N'\cap M^\omega$ into $N_\omega$, because it is $N$-bimodular, so its restriction to $N'\cap M^\omega$ is the conditional expectation onto $N_\omega$. Consequently, for $x\in N_\omega$ we have $e_{N_\omega} e_{M_\omega} x=E_{N^\omega}(\Phi(x))$. Since $E_{N^\omega}$ is given by $E_N$ in each coordinate, $Tx=(\Delta x_j)_\omega$. The last formula follows from \eqref{T-dist} and \eqref{commutator}.
\end{proof}

\begin{remark}\label{general}
The description of $T$ in Lemma~\ref{compression} is not special to our commuting squares. Let $N\subset M$ be an irreducible inclusion of $\mathrm{II}_1$ factors of finite index and let $(m_i)$ be an orthonormal basis of $M$ over $N$ in the sense of \cite{PP}, so that $y=\sum_i m_iE_N(m_i^*y)$ for $y\in M$ and $\sum_i m_im_i^*=[M:N]$. Then
\[
 E_{M_\omega}(x)=\frac1{[M:N]}\sum_i m_i x m_i^*\qquad\text{for }x\in N'\cap M^\omega .
\]
Indeed, the computation in the proof of Lemma~\ref{compression} shows that the right hand side commutes with $M$, and it is equal to $x$ if $x\in M_\omega$. For $y\in M_\omega$ we have $E_M(xy)\in N'\cap M=\C$ and therefore $\tr(m_ixm_i^*y)=\tr(xy\,m_i^*m_i)=\tr(xy)\tr(m_i^*m_i)$, which proves the formula. Consequently $T((x_j)_\omega)=((I-L)x_j)_\omega$ for $(x_j)_\omega\in N_\omega$, where
\[
 L(x)=\frac1{[M:N]}\sum_iE_N(m_i x m_i^*),\qquad x\in N .
\]
Thus the central sequence angles of $N\subset M$ are determined by the behaviour of the unital completely positive map $L$ on the central sequences of $N$.
\end{remark}

\begin{example}\label{crossed}
Let $G$ be a finite group with an outer action on $R$ and consider $R\subset R\rtimes G$. Taking the unitaries which implement the action as a basis in Remark~\ref{general}, we see that $L$ is the conditional expectation of $R$ onto the fixed point algebra $R^G$. Hence $T$ is a projection, and $R\subset R\rtimes G$ has no central sequence angles in $(0,\pi/2)$.
\end{example}

We return to the inclusion $N\subset M$ defined by \eqref{grid}. For a matrix algebra $A$ we denote by $A^\circ$ the orthogonal complement of $\C 1$ in $L^2(A)$, that is, the space of matrices of trace zero. We have the orthogonal decomposition
\begin{equation}\label{new-summands}
 L^2(N)=\C 1\oplus\bigoplus_{j\geq 1}\cH_j,\qquad
 \cH_j=L^2(R_j)\ominus L^2(R_{j-1})=L^2(R_{j-1})\otimes A_j^\circ.
\end{equation}
By Lemma~\ref{compression}(2) each $\cH_j$ reduces $\Delta$, and the restriction of $\Delta$ to $\cH_j$ is the restriction of $\Delta_{W_j}$. It depends only on $U_1,\ldots,U_j$. On the elements of the new tensor factor $A_j$ it depends only on $U_j$:

\begin{lemma}\label{single}
Let $W$ be a magic unitary over $R_*$ and $U$ a magic unitary over $A$. For $z\in A$ we have
\begin{equation}\label{pure}
 L_{UW}(1\otimes z)=1\otimes\frac1n\sum_{a,b=1}^n U_{ab}zU_{ab}.
\end{equation}
\end{lemma}
\begin{proof}
By \eqref{product} and \eqref{LW},
\[
 L_{UW}(1\otimes z)=\frac1n\sum_{a,b,c}\Big(\sum_i W_{bi}W_{ci}\Big)\otimes U_{ab}zU_{ac}.
\]
The sum in parentheses is $\delta_{bc}1$, by the column relations for $b\neq c$ and by the row relations for $b=c$.
\end{proof}

\subsection*{Twisted operators}
In Sections~\ref{last} and~\ref{exp} we need the following variants of the operators \eqref{LW}. Let $W$ be a magic unitary over a matrix algebra $R_*$ and let $\tau$ be a permutation of $\{1,\ldots,n\}$. On $L^2(R_*)$ define
\begin{equation}\label{perm}
 K_{ab}(\xi)=\sum_{i=1}^n W_{ai}\,\xi\, W_{bi},\qquad
 L_W^\tau=\frac1n\sum_{a=1}^n K_{a,\tau(a)},\qquad \Delta_W^\tau=I-L_W^\tau.
\end{equation}
Write $K(W)=(K_{ab})$. Thus $L_W^{\id}=L_W$.

\begin{lemma}\label{twisted-lemma}
Let $W$ be a magic unitary over $R_*$ and let $\tau$ be a permutation of $\{1,\ldots,n\}$.
\begin{enumerate}
\item Each $K_{ab}$ is an orthogonal projection, $\sum_bK_{ab}=I=\sum_bK_{ba}$ for every $a$, and $K_{ab}(1)=\delta_{ab}1$. In particular, the matrix $K(W)$ is a unitary operator on $H\otimes L^2(R_*)$.
\item The operator $L_W^\tau$ is a positive contraction, and for $\xi\in L^2(R_*)$,
\begin{equation}\label{intertwining}
 \big\langle\Delta_W^\tau\xi,\xi\big\rangle
 =\frac{1}{2n}\sum_{a,i=1}^n\|W_{ai}\xi-\xi W_{\tau(a),i}\|_2^2.
\end{equation}
\end{enumerate}
\end{lemma}

\begin{proof}
(1) The maps $\xi\mapsto W_{ai}\xi W_{bi}$, $1\leq i\leq n$, are mutually orthogonal projections, by the row relations. Hence $K_{ab}$ is a projection. The remaining assertions follow from the row and column relations. A matrix of projections with these properties is unitary.

(2) The first assertion follows from (1). Expanding the squares on the right hand side of \eqref{intertwining} and using the row relations we obtain $\|\xi\|_2^2-n^{-1}\sum_a\langle K_{a,\tau(a)}\xi,\xi\rangle$.
\end{proof}

\subsection*{Passing to the next row}
The estimates in Sections~\ref{last} and~\ref{exp} depend on the preceding rows only through
$K(W)$. In Section~\ref{chains} we shall average principal submatrices of $K(W)$, and in
Section~\ref{realindices} we shall keep only the terms coming from five leaves. We therefore
record the properties needed for the estimates.

Let $K=(K_{ab})_{a,b=1}^n$ be a matrix of operators on a finite dimensional Hilbert space $E$ with
\begin{equation}\label{matrix-sums}
 K_{ab}\geq0,\qquad \sum_b K_{ab}\leq I,\qquad \sum_a K_{ab}\leq I .
\end{equation}
These conditions pass to principal submatrices and to averages. They imply that $K$ is a contraction
on $H\otimes E$. Indeed,
\[
 \left|\sum_{a,b}\langle K_{ab}\xi_b,\eta_a\rangle\right|
 \leq\left(\sum_{a,b}\|K_{ab}^{1/2}\xi_b\|^2\right)^{1/2}
      \left(\sum_{a,b}\|K_{ab}^{1/2}\eta_a\|^2\right)^{1/2}
 \leq\|\xi\|\,\|\eta\|.
\]
As in \eqref{perm}, put
\[
 L^\tau(K)=\frac1n\sum_a K_{a,\tau(a)},\qquad
 \Delta^\tau(K)=I-L^\tau(K),
\]
omitting $\tau$ for the identity permutation. Both operators are positive contractions.
For a magic unitary $U$ over $A$ define the matrix
$K^U$ of operators on $E\otimes L^2(A)$ by
\begin{equation}\label{matrix-update}
 (K^U)_{ab}=\sum_{i,j}K_{ij}\otimes (Y\mapsto U_{ai}Y U_{bj}).
\end{equation}
In particular, \eqref{product} gives $K(W)^U=K(UW)$, so $\Delta^\tau(K(W)^U)=\Delta^\tau_{UW}$.
The matrix $K^U$ again satisfies \eqref{matrix-sums}. Indeed, the maps on the second factor are
orthogonal projections, since left and right multiplication commute. Summing over $b$ gives
\[
 \sum_b(K^U)_{ab}=\sum_i\Big(\sum_j K_{ij}\Big)\otimes (Y\mapsto U_{ai}Y)\leq I ,
\]
and the column sums are treated in the same way.

In both of the next two sections $U$ has the form
\begin{equation}\label{diagonal-form}
 U_{ab}=\sum_{r=1}^nf_r(a)\overline{f_r(b)}\,u_r,
\end{equation}
where $(f_r)$ is an orthonormal basis of $H$ and the $u_r$ are unitaries in $A$. Put
\[
 \Kh_{rr'}=\sum_{a,b}\overline{f_r(a)} f_{r'}(b) K_{ab},\qquad
 \mu_{rr'}^\tau=\sum_a f_r(a)\overline{f_{r'}(\tau(a))},\qquad \Psi_{rr'}(z)=u_rzu_{r'}^*\quad(z\in L^2(A)).
\]
Then $\Kh$ is the matrix of $K$ in the basis $(f_r)$ of the first factor, so it is a contraction.
For real $f_r$ the operator $\Kh_{rr}$ is self-adjoint, since each $K_{ab}$ is.
The matrix $\mu^\tau$ represents the permutation $x\mapsto x\circ\tau$ in the basis
$(\overline{f_r})$, so it is unitary. Substituting \eqref{diagonal-form} in \eqref{matrix-update}, using $U_{bj}=U_{bj}^*$
for the right multiplication and summing over $a$ with $b=\tau(a)$, gives
\begin{equation}\label{twisted}
 L^\tau(K^U)=\frac1n\sum_{r,r'}\mu^\tau_{rr'}\,\Kh_{rr'}\otimes\Psi_{rr'},\qquad
 L(K^U)=\frac1n\sum_r\Kh_{rr}\otimes\Ad(u_r).
\end{equation}
The second formula follows from the first since $\mu^{\id}=I$. Taking all $u_r=1$ gives
$\sum_r\Kh_{rr}=nL(K)$. For $K=K(W)$ we also have $\Kh_{rr}(1)=1$ by Lemma~\ref{twisted-lemma}.

\section{The dihedral magic unitaries}\label{last}

In this section we study the magic unitaries $\Udih_\varphi$ of \eqref{UII-intro}. They produce an eigenvector of $\Delta$ with a prescribed small eigenvalue. We also estimate $\Delta$ on the corresponding summand in \eqref{new-summands}. The estimate requires a condition on the preceding magic unitaries, which will be established in Section~\ref{exp}.

\subsection*{The eigenvalue}
We use the orthonormal basis $1,Z,X,Y$ of $L^2(M_2(\C))$, where
\[
 Z=\begin{pmatrix}1&0\\0&-1\end{pmatrix},\qquad
 X=\begin{pmatrix}0&1\\1&0\end{pmatrix},\qquad
 Y=\begin{pmatrix}0&-i\\i&0\end{pmatrix}.
\]
For $0\leq\varphi\leq\pi/2$ let
\begin{equation}\label{rotations}
 v_\pm=\cos(\varphi/2)Z\ \pm\ \sin(\varphi/2)X,\qquad
 \Udih_\varphi=U(v_+)_{\{1,3\}}\oplus U(v_-)_{\{4,5\}}\oplus I.
\end{equation}
Since $XZ=-ZX$, the matrices $v_\pm$ are self-adjoint unitaries, and $v_+v_-=\cos\varphi\,1+\sin\varphi\,XZ$ is the rotation matrix of angle $\varphi$. Thus $v_+$ and $v_-$ generate a dihedral group. Explicitly, the entries of $U=\Udih_\varphi$ are
\[
 U_{11}=U_{33}=\tfrac12(1+v_+),\quad U_{13}=U_{31}=\tfrac12(1-v_+),\quad
 U_{44}=U_{55}=\tfrac12(1+v_-),\quad U_{45}=U_{54}=\tfrac12(1-v_-),
\]
$U_{aa}=1$ for $a\notin\{1,3,4,5\}$, and all other entries are $0$. Hence for $z\in M_2(\C)$,
\[
 \sum_{a,b=1}^nU_{ab}zU_{ab}=(n-4)z+(z+v_+zv_+)+(z+v_-zv_-).
\]
A direct computation gives
\begin{equation}\label{adjoints}
 \begin{aligned}
 v_\pm Z v_\pm&=\cos\varphi\, Z\ \pm\ \sin\varphi\, X,\\
 v_\pm X v_\pm&=\pm\sin\varphi\, Z-\cos\varphi\, X,\qquad
 v_\pm Yv_\pm=-Y .
 \end{aligned}
\end{equation}
The opposite signs in \eqref{rotations} are chosen so that adding the two conjugations cancels the $X$ term in the first equation and the $Z$ term in the second. By Lemma~\ref{single} we obtain, for every magic unitary $W$ over a matrix algebra $R_*$ and $U=\Udih_\varphi$,
\begin{equation}\label{three}
 \begin{aligned}
 \Delta_{UW}(1\otimes Z)&=\frac{2(1-\cos\varphi)}{n}\,1\otimes Z,\\
 \Delta_{UW}(1\otimes X)&=\frac{2(1+\cos\varphi)}{n}\,1\otimes X,\\
 \Delta_{UW}(1\otimes Y)&=\frac4n\,1\otimes Y.
 \end{aligned}
\end{equation}
Throughout this section we put
\[
 d=\frac{2(1-\cos\varphi)}{n}.
\]
Suppose that $U_j=\Udih_\varphi$ for infinitely many $j$ in the construction of Section~\ref{construction}, and let $Z_j$ denote the matrix $Z$ in the tensor factor $A_j=M_2(\C)$ of $N$. Since $Z_j$ commutes with $R_{j-1}$, these elements form a central sequence of trace-zero unitaries of $N$. By \eqref{three} and Lemma~\ref{compression} its class in $N_\omega$ is an eigenvector of $T$ with eigenvalue $d$.

\subsection*{A cancellation between consecutive rows}
The dihedral magic unitaries cannot be used alone. Suppose that $U_j=U=\Udih_\varphi$ and $U_{j+1}=U'=\Udih_{\varphi'}$. Since $Y$ anticommutes with $Z$ and with $X$, we have $Yv_\pm Y=-v_\pm$. Thus conjugation by $Y$ exchanges the two spectral projections of $v_+$ and those of $v_-$. With the permutation
\[
 \sigma=(1\,3)(4\,5)
\]
of the points this says that
\begin{equation}\label{Y-sigma}
 YU_{ab}Y=U_{\sigma(a),b}=U_{a,\sigma(b)}\qquad\text{for all }a,b,
\end{equation}
and the same holds for $U'$. In the magic unitary $U'U$ over $A_j\otimes A_{j+1}$ the two permutations cancel:
\[
 (Y\otimes Y)(U'U)_{ai}(Y\otimes Y)
 =\sum_b U_{\sigma(b),i}\otimes U'_{a,\sigma(b)}
 =(U'U)_{ai}.
\]
By \eqref{coordinates} the unitary $Y\otimes Y\in A_j\otimes A_{j+1}$ therefore commutes with every $p_i$. If this happens for infinitely many $j$, we obtain a trace-zero unitary in $M'\cap N^\omega$, and $T$ has no positive lower bound on $L^2_0(N_\omega)$.

This example shows that $\Delta$ must be estimated on the whole summand $\cH_j=L^2(R_{j-1})\otimes A_j^\circ$ of \eqref{new-summands}, and not only on $1\otimes A_j^\circ$. For $A_j=M_2(\C)$ this summand consists of the vectors
\begin{equation}\label{mixed-vector}
 \eta=z\otimes Z+x\otimes X+y\otimes Y,\qquad z,x,y\in L^2(R_{j-1}),
\end{equation}
and $\|\eta\|_2^2=\|z\|_2^2+\|x\|_2^2+\|y\|_2^2$.

\subsection*{The estimate}
Let $K$ satisfy \eqref{matrix-sums} on $E$ and put $U=\Udih_\varphi$. The two vectors
\[
 f_+=(\delta_1-\delta_3)/\sqrt2,\qquad f_-=(\delta_4-\delta_5)/\sqrt2
\]
span the $(-1)$-eigenspace of $\sigma$. Complete them to a real orthonormal basis $(f_r)$ of $H$.
In \eqref{diagonal-form} the corresponding unitaries are $v_+,v_-$ and $1$ on the remaining
$n-2$ vectors. Write $\Kh_r=\Kh_{rr}$ and denote by $\Kh_\pm$ the two operators corresponding to
$f_\pm$. By \eqref{twisted},
\begin{equation}\label{LUW-second}
 L(K^U)=\frac1n\Big(\sum_{r\neq\pm}\Kh_r\otimes I+
             \Kh_+\otimes\Ad(v_+)+\Kh_-\otimes\Ad(v_-)\Big).
\end{equation}
Taking all $u_r=1$ in \eqref{twisted} and using the signs of $\sigma$ in this basis gives
\begin{equation}\label{L-sigma}
 L^\sigma(K)=\frac1n\Big(\sum_{r\neq\pm}\Kh_r-\Kh_+-\Kh_-\Big)
            =L(K)-\frac2n(\Kh_++\Kh_-).
\end{equation}
When $\varphi=0$, conjugation by $v_\pm=Z$ fixes $Z$ and changes the signs of $X$ and $Y$.
Thus $\Delta(K^U)$ acts by $\Delta(K)$ on the coefficient of $Z$ and by $\Delta^\sigma(K)$ on
those of $X$ and $Y$. We show that a lower bound for the latter operator controls the mixed terms
when $\varphi$ is small.

\begin{lemma}\label{lastrow}
Let $K$ satisfy \eqref{matrix-sums} on $E$ and let $U=\Udih_\varphi$. Suppose that
$\Delta^\sigma(K)\geq\gamma I$ on $E$, where $0<\gamma\leq1/n$, and that
$d=2(1-\cos\varphi)/n\leq\gamma/10$. Then for $z,x,y\in E$ and
$\eta=z\otimes Z+x\otimes X+y\otimes Y$ we have
\begin{equation}\label{cost}
 \langle\Delta(K^U)\eta,\eta\rangle\geq
 d\,\|z\|^2+\tfrac12\langle\Delta(K)z,z\rangle
       +\tfrac\gamma8\big(\|x\|^2+\|y\|^2\big).
\end{equation}
In particular, $\Delta(K^U)\geq dI$ on $E\otimes M_2(\C)^\circ$.
\end{lemma}

\begin{proof}
Put $c_\varphi=\cos\varphi$, $s_\varphi=\sin\varphi$, $J=\Kh_+-\Kh_-$, $\Delta_\pm=I-\Kh_\pm$ and
\[
 \Delta'=\frac1n\sum_{r\neq\pm}(I-\Kh_r).
\]
The operators $\Kh_r$ are self-adjoint contractions, so $\Delta'\geq0$ and $0\leq\Delta_\pm\leq2I$.
By \eqref{adjoints}, \eqref{LUW-second} and \eqref{L-sigma}, the operator $\Delta(K^U)$ maps
$y\otimes Y$ to $\Delta^\sigma(K)y\otimes Y$. On the vectors $z\otimes Z+x\otimes X$ its matrix is
\[
 dI+(1-c_\varphi)\begin{pmatrix}\Delta'&0\\0&\Delta'\end{pmatrix}
   +c_\varphi\begin{pmatrix}\Delta(K)&0\\0&\Delta^\sigma(K)\end{pmatrix}
   -\frac{s_\varphi}{n}\begin{pmatrix}0&J\\J&0\end{pmatrix}.
\]
To control the last term we use
\[
 J^2=(\Delta_--\Delta_+)^2\leq 2(\Delta_+^2+\Delta_-^2)
 \leq4(\Delta_++\Delta_-)\leq 4n\Delta(K),
\]
since $\sum_r(I-\Kh_r)=n\Delta(K)$. Write $h=\langle\Delta(K)z,z\rangle$.
As $s_\varphi^2\leq 2(1-c_\varphi)=nd$, the mixed term is bounded in absolute value by
\[
 \frac{2s_\varphi}{n}\,|\langle Jz,x\rangle|
 \leq \frac{2s_\varphi}{n}\,\sqrt{4nh}\,\|x\|
 \leq 4\sqrt{dh}\,\|x\|
 \leq \tfrac49 h+9d\,\|x\|^2.
\]
The remaining terms contribute at least
$d\|z\|^2+c_\varphi h+(d+c_\varphi\gamma)\|x\|^2+\gamma\|y\|^2$.
Since $c_\varphi=1-nd/2\geq19/20$, we have $c_\varphi-4/9\geq1/2$ and
$c_\varphi\gamma-8d\geq\gamma/8$. This proves \eqref{cost}, and $\gamma/8\geq d$.
\end{proof}

The bound is attained whenever $\Delta(K)$ has nonzero kernel. Indeed, if $e\in\ker\Delta(K)$,
then $K_{aa}e=e$ for every $a$, since $L(K)$ is the average of the positive contractions $K_{aa}$.
By \eqref{matrix-sums}, $K_{ab}e=0$ for $a\ne b$. Thus \eqref{matrix-update} gives the formula of
Lemma~\ref{single} with $e$ in place of $1$, and \eqref{three} gives
$\Delta(K^U)(e\otimes Z)=d(e\otimes Z)$.

\section{The modular magic unitaries}\label{exp}

We now study the magic unitaries which precede those of Section~\ref{last}. Let $K$ satisfy
\eqref{matrix-sums} on $E$ and let $U$ be a magic unitary over $A$. We want two estimates.
First, $U$ should introduce no small eigenvalues on the new summand, that is,
\begin{equation}\label{ordinary-gap}
 \Delta(K^U)\geq\gamma I\quad\text{on }E\otimes A^\circ.
\end{equation}
Second, in order to apply Lemma~\ref{lastrow} at the next step, we need
\begin{equation}\label{permuted-gap}
 \Delta^\sigma(K^U)\geq\gamma I\quad\text{on }E\otimes L^2(A),\qquad\text{where }\sigma=(1\,3)(4\,5).
\end{equation}
The constant $\gamma>0$ must be independent of $E$ and $K$.

\subsection*{The magic unitaries}
Let $\Gamma=\Z_2*\Z_3$, with generators $s$ and $t$ of orders $2$ and $3$, and let $\pi$ be a finite dimensional unitary representation of $\Gamma$ on a space $V_\pi$. With the notation of \eqref{cyclic}, put
\begin{equation}\label{block}
 \Umod_\pi=U(\pi(s))_{\{1,2\}}\oplus U(\pi(t))_{\{3,4,5\}}\oplus I .
\end{equation}
This is a magic unitary over $A=\End(V_\pi)$. Its entries with indices in $\{1,2\}$ are the two spectral projections of $\pi(s)$, and its entries with indices in $\{3,4,5\}$ are the three spectral projections of $\pi(t)$. Let $\zeta=e^{2\pi i/3}$ and consider the orthonormal basis of $H$ formed by the vectors
\begin{equation}\label{fourier}
 f_0=\tfrac1{\sqrt2}(\delta_1+\delta_2),\quad f_s=\tfrac1{\sqrt2}(\delta_1-\delta_2),\quad
 f'_0=\tfrac1{\sqrt3}(\delta_3+\delta_4+\delta_5),\quad
 f_{t^{\pm1}}=\tfrac1{\sqrt3}(\zeta^{\pm1}\delta_3+\zeta^{\pm2}\delta_4+\delta_5)
\end{equation}
and $\delta_a$ for $a>5$. We assign to each vector $f$ of this basis a \emph{label} $g(f)\in\Gamma$, namely $g(f_s)=s$, $g(f_t)=t$, $g(f_{t^{-1}})=t^{-1}$, and $g(f)=1$ for the other basis vectors. By \eqref{cyclic-diagonal}, $\Umod_\pi$ is of the form \eqref{diagonal-form} for this basis, with the unitaries $u_f=\pi(g(f))$. The point of the choice of the pair $\{1,2\}$ and the triple $\{3,4,5\}$ is that the permutation $\sigma$ maps the vector $f_0$ to $(\delta_2+\delta_3)/\sqrt2$, which is orthogonal neither to $f_s$ nor to $f_t$.

\subsection*{The groups $\mathrm{PSL}_2(\F_p)$}
We use the classical isomorphism of $\Gamma$ with the modular group $\mathrm{PSL}_2(\Z)$ (see for instance \cite{Se}), given by
\[
 s=\begin{pmatrix}0&-1\\1&0\end{pmatrix},\qquad
 t=\begin{pmatrix}0&-1\\1&1\end{pmatrix}
 \qquad\text{modulo }\{\pm I\}.
\]
For a prime $p\geq 5$ let $G_p=\mathrm{PSL}_2(\F_p)$. We denote the images of $s,t$ in $G_p$ by the same letters, and we regard the representations of $G_p$ as representations of $\Gamma$. We need three facts about these groups.

The first is a uniform spectral gap. There is a constant $0<\kappa\leq 1$ such that for every prime $p\geq5$, every unitary representation $\rho$ of $G_p$ without nonzero invariant vectors and every vector $\xi$ in the space of $\rho$,
\begin{equation}\label{expansion}
 \max\big(\|\rho(s)\xi-\xi\|,\ \|\rho(t)\xi-\xi\|\big)\geq\kappa\|\xi\| .
\end{equation}
This is property $(\tau)$ of $\mathrm{SL}_2(\Z)$ with respect to its congruence subgroups, which is a consequence of Selberg's theorem \cite[Chapter~4]{Lu}; see also \cite{KLN}.

The second is the classical fact that every nontrivial irreducible representation of $G_p$ has dimension at least $(p-1)/2$. Indeed, the restriction of such a representation to the group of upper unipotent matrices contains a nontrivial character, since the conjugates of this group generate $G_p$. Conjugation by the diagonal matrices $\operatorname{diag}(a,a^{-1})$ multiplies the characters of this group by $a^2$, and the orbit of a nontrivial character has $(p-1)/2$ elements.

The third concerns the permutation representation $\pi_p$ of $G_p$ on the $p$-dimensional space
\[
 V_p=\ell^2_0(\mathbf P^1(\F_p))
\]
of functions with zero sum on the projective line. This representation is irreducible, since the action of $G_p$ on $\mathbf P^1(\F_p)$ is doubly transitive. A nonidentity element of $G_p$ has at most two fixed points on $\mathbf P^1(\F_p)$. Hence the normalized trace of $\pi_p$ satisfies
\begin{equation}\label{characters}
 |\tr(\pi_p(g))|=\frac{|\#\operatorname{Fix}(g)-1|}{p}\leq\frac1p\qquad\text{for }g\in G_p,\ g\ne 1.
\end{equation}
We shall use \eqref{characters} in Section~\ref{tower-section}. We put
\[
 \Umod_p=\Umod_{\pi_p},
\]
a magic unitary over $\End(V_p)=M_p(\C)$. This is the magic unitary \eqref{UI-intro} of the introduction.

\begin{proposition}\label{both}
Let $K$ satisfy \eqref{matrix-sums} on $E$ and let $p$ be a prime with $p-1\geq4\dim E$.
Then $U=\Umod_p$ satisfies \eqref{ordinary-gap} and \eqref{permuted-gap} with
$\gamma=\kappa^2/(48n)$.
\end{proposition}

\subsection*{A rank estimate}
Suppose a unit vector in one of the spaces in \eqref{ordinary-gap} or \eqref{permuted-gap} makes
the corresponding quadratic form small. Its Schmidt decomposition gives an operator of
Hilbert--Schmidt norm one which almost commutes with both generators. By \eqref{expansion} it
must be close to its average under conjugation. We show that its rank is too small for this.

In Section~\ref{realindices} we also need $G_p\times G_{p'}$ for distinct primes $p,p'\geq5$,
with $s,t$ reduced simultaneously modulo $p$ and $p'$. By the Chinese remainder theorem these
products are congruence quotients, so we may use the same $\kappa$ in \eqref{expansion}.
Let $p_*$ be the smallest prime involved. The dimension bound $(p_*-1)/2$ follows by restricting
to a factor acting nontrivially.

\begin{lemma}\label{rank-lemma}
Let $E$ and $\cX$ be finite dimensional Hilbert spaces. Let $B=(B_{rr'})$ be a contraction on
$\C^m\otimes E$ and $\mu=(\mu_{rr'})$ a scalar unitary matrix of size $m$.
For each pair with $\mu_{rr'}\ne0$ let $\Psi_{rr'}$ be a unitary on $\cX$. Put
\[
 D=mI-\sum_{r,r'}\mu_{rr'}B_{rr'}\otimes\Psi_{rr'},
\]
where zero coefficients are omitted. Let $\rho$ be a unitary representation of $G_p$ or of
$G_p\times G_{p'}$ as above on $\cX$, without nonzero invariant vectors. Suppose that
$p_*-1\geq4\dim E$ and that $\rho(s)$ and $\rho(t)$ each occur among the $\Psi_{rr'}$ with
$|\mu_{rr'}|^2\geq a>0$. Then
\[
 \Re\langle D\eta,\eta\rangle\geq \frac{a\kappa^2}{8}\|\eta\|^2
 \qquad(\eta\in E\otimes\cX).
\]
\end{lemma}

\begin{proof}
Write a unit vector $\eta$ in Schmidt form $\eta=\sum_i c_i\,\xi_i\otimes\chi_i$, where
$c_i>0$, $\sum_i c_i^2=1$ and both families are orthonormal. Let $\Lambda$ be the positive
operator on $\cX$ given by $\Lambda\chi_i=c_i\chi_i$ and zero on the orthogonal complement.
Then $\Tr\Lambda^2=1$ and $\operatorname{rank}\Lambda\leq\dim E$. Here $\Tr$ denotes the ordinary
trace and $\|\cdot\|_{\HS}$ the associated Hilbert--Schmidt norm. To eliminate the matrix $B$, expand
\[
 \langle(mI-D)\eta,\eta\rangle
 =\sum_{r,r',i,j}c_i c_j\,\langle B_{rr'}\xi_j,\xi_i\rangle\,
                  \mu_{rr'}\langle\Psi_{rr'}\chi_j,\chi_i\rangle
\]
and apply $2|uv|\leq|u|^2+|v|^2$ with $u=\langle B_{rr'}\xi_j,\xi_i\rangle$ and
$v=\mu_{rr'}\langle\Psi_{rr'}\chi_j,\chi_i\rangle$. The first sum is at most
\[
 \tfrac12\sum_{r,r',i,j}(c_i^2+c_j^2)|\langle B_{rr'}\xi_j,\xi_i\rangle|^2\leq m,
\]
since in a basis extending the $\xi_i$ each scalar row and column of $B$ has squared norm at
most one. For the second sum we use
\[
 \sum_{i,j}c_i c_j|\langle\Psi_{rr'}\chi_j,\chi_i\rangle|^2
 =\Tr(\Lambda\Psi_{rr'}\Lambda\Psi_{rr'}^*)
 =1-\tfrac12\|[\Lambda,\Psi_{rr'}]\|_{\HS}^2.
\]
Adding the two bounds and using $\sum_{r,r'}|\mu_{rr'}|^2=m$ gives
\begin{equation}\label{rank-est}
 4\Re\langle D\eta,\eta\rangle
 \geq\sum_{r,r'}|\mu_{rr'}|^2\|[\Lambda,\Psi_{rr'}]\|_{\HS}^2 .
\end{equation}

Let $\Lambda_0$ be the average of $\rho(g)\Lambda\rho(g)^*$ over the group. Each eigenspace of
$\Lambda_0$ for a nonzero eigenvalue is invariant under $\rho$ and hence has dimension at least
$(p_*-1)/2$. Since $\Lambda_0\geq0$ and $\Tr\Lambda_0=\Tr\Lambda$,
\[
 \|\Lambda_0\|_{\HS}^2\leq\|\Lambda_0\|\Tr\Lambda_0
 \leq\frac{2(\Tr\Lambda)^2}{p_*-1}
 \leq\frac{2\operatorname{rank}\Lambda}{p_*-1}\leq\frac12 .
\]
Averaging is the orthogonal projection onto the invariant vectors for the conjugation
representation. Applying \eqref{expansion} to $\Lambda-\Lambda_0$ gives
\[
 \max_{g=s,t}\|[\Lambda,\rho(g)]\|_{\HS}^2
 \geq\kappa^2\|\Lambda-\Lambda_0\|_{\HS}^2\geq\kappa^2/2 .
\]
The assertion follows from \eqref{rank-est}.
\end{proof}

\begin{proof}[Proof of Proposition~\ref{both}]
Take $A=\End(V_p)$ and use \eqref{twisted} in the basis \eqref{fourier}.
For $\tau=\id,\sigma$ the operator $n\Delta^\tau(K^U)$ has the form $D$ of
Lemma~\ref{rank-lemma}, with $m=n$, $B=\Kh$ a contraction and $\mu=\mu^\tau$.

For $\tau=\id$ only the conjugations $\Psi_{rr}=\Ad(u_r)$ occur, with coefficient $1$.
On $\cX=A^\circ$ the terms for $f_s,f_t$ give the generators of the conjugation representation
of $G_p$. It has no nonzero invariant vectors since $\pi_p$ is irreducible.

For $\tau=\sigma$ take $\cX=L^2(A)$ and $f_{r'}=f_0$, so $u_{r'}=1$. Taking $f_r=f_s,f_t$
gives left multiplication by $\pi_p(s),\pi_p(t)$, respectively. This representation is a
multiple of $\pi_p$ and has no nonzero invariant vectors. Since $\sigma$ takes $f_0$ to
$(\delta_2+\delta_3)/\sqrt2$, the two squared coefficients are
\[
 \Big|\sum_a f_s(a) f_0(\sigma(a))\Big|^2=\frac14,\qquad
 \Big|\sum_a f_t(a) f_0(\sigma(a))\Big|^2=\frac16 .
\]
Thus in both cases we may take $a=1/6$ in Lemma~\ref{rank-lemma} and divide by $n$.
\end{proof}

\section{The standard invariant}\label{tower-section}

\subsection*{The sequence of magic unitaries}
The magic unitaries $\Udih_\varphi$ and $\Umod_p$ were defined in terms of the points $1,\ldots,5$. For $1\leq\ell\leq n-4$ we denote by
\[
 \Udih_{\varphi,\ell}\qquad\text{and}\qquad\Umod_{p,\ell}
\]
the magic unitaries defined in the same way, with the points $1,\ldots,5$ replaced by $\ell,\ldots,\ell+4$, in this order, and we put $\sigma_\ell=(\ell\ \,\ell+2)(\ell+3\ \,\ell+4)$. The results of Sections~\ref{last} and~\ref{exp} hold for these magic unitaries, with $\sigma_\ell$ in place of $\sigma$, since their proofs do not depend on the labelling of the points.

We now specify the sequence $(U_j)_{j\geq1}$ of magic unitaries in the construction of Section~\ref{construction}. For $m\geq1$ let $\ell_m\in\{1,\ldots,n-4\}$ be congruent to $m$ modulo $n-4$. Thus $\ell_m$ runs through $1,\ldots,n-4$ repeatedly. For $m=1,2,\ldots$ we put
\begin{equation}\label{sequence}
 \begin{aligned}
 U_{2m-1}&=\Umod_{p_m,\ell_m} &&\text{over }A_{2m-1}=M_{p_m}(\C),\\
 U_{2m}&=\Udih_{\varphi_m,\ell_m}&&\text{over }A_{2m}=M_2(\C),
 \end{aligned}
\end{equation}
where $p_m$ is a prime with $p_m-1\geq 4\dim_\C R_{2m-2}$, chosen inductively, and where $\varphi_m\in[0,\pi/2]$ are arbitrary numbers, which we call the \emph{rotation parameters}. Note that $p_m\to\infty$. For instance, for $n=5$ we may take $p_1=5$. Then $R_2=M_5(\C)\otimes M_2(\C)$ has dimension $100$, and we may take $p_2=401$.

In the rest of this section, $N\subset M$ denotes the inclusion associated in Section~\ref{construction} with the sequence \eqref{sequence}.

\begin{proposition}\label{planar}
For any choice of the rotation parameters, $M$ is a factor and $N\subset M$ is an irreducible subfactor of the hyperfinite $\mathrm{II}_1$ factor with index $n$ and principal graph $A_\infty$. Its standard invariant is $\TL(\sqrt n)$.
\end{proposition}

The proof occupies the rest of this section. We first describe the Jones tower of $N\subset M$ in terms of the commuting squares \eqref{grid}. This reduces the computation of the higher relative commutants to a problem on the finite dimensional space $H^{\otimes k}$.

\subsection*{The tower of commuting squares}
We let $D$ act on $H$ by diagonal operators, so that $q_i$ is the projection onto $\C\delta_i$. The tower obtained by iterating the basic construction for $\C\subset D$ is
\[
 F_0=\C\subset F_1=D\subset F_2\subset F_3\subset\cdots,\qquad
 F_{2h}=\End(H^{\otimes h}),\qquad
 F_{2h+1}=F_{2h}\otimes D,
\]
where in $F_{2h+1}\subset F_{2h+2}=\End(H^{\otimes(h+1)})$ the algebra $D$ acts on the last copy of $H$. The Jones projection $e_{2h+1}\in F_{2h+2}$ is the projection onto the vector $n^{-1/2}\sum_i\delta_i$ in the last copy of $H$, and $e_{2h}\in F_{2h+1}$ is the projection onto the span of the vectors $\delta_i\otimes\delta_i$ in the last two copies of $H$. Tensoring with $R_j$, we obtain in row $j$ of \eqref{grid} the tower
\[
 R_j=F_0\otimes R_j\ \subset\ D\otimes R_j=F_1\otimes R_j\ \subset\
 F_2\otimes R_j\ \subset\ F_3\otimes R_j\ \subset\ \cdots .
\]

Next we define the embedding of $F_k\otimes R_{j-1}$ in $F_k\otimes R_j=F_k\otimes R_{j-1}\otimes A_j$. Let $U=U_j$ and regard it as the unitary $\sum_{a,b}E_{ab}\otimes U_{ab}$ in $\End(H)\otimes A_j$, where $E_{ab}$ are the matrix units of $\End(H)$. For $k=2h$ the embedding is
\begin{equation}\label{vertical}
 x\otimes y\longmapsto U^{[h]}(x\otimes y\otimes 1)U^{[h]*},\qquad U^{[h]}=U^{(1)}U^{(2)}\cdots U^{(h)},
\end{equation}
for $x\in F_{2h}$ and $y\in R_{j-1}$. Here $U^{(i)}$ denotes the unitary $U$ acting on the $i$th copy of $H$ and on $A_j$. Thus all the $U^{(i)}$ act on the same algebra $A_j$, and they do not commute with each other. For $k=2h-1$ the embedding is the restriction of \eqref{vertical} to $F_{2h-1}\otimes R_{j-1}$. This is consistent, and for $k=1$ it is the embedding \eqref{embedding}, because of the following two facts. First, on $F_{2h-2}\otimes R_{j-1}$ the map \eqref{vertical} agrees with the map defined by $U^{[h-1]}$, since $U^{(h)}$ commutes with $x\otimes y\otimes 1$ if $x\in F_{2h-2}$. Second,
\[
 U(q_i\otimes 1)U^*=\sum_a q_a\otimes U_{ai}
\]
by the column relations, so that \eqref{vertical} maps $F_{2h-1}\otimes R_{j-1}$ into $F_{2h-1}\otimes R_j$.

These embeddings are trace preserving unital $*$-homomorphisms. They map each Jones projection $e_k\otimes1$ to $e_k\otimes1$. Indeed, the relations of Definition~\ref{def-magic} imply that $U$ and $U^*$ fix the vectors $n^{-1/2}\sum_i\delta_i\otimes v$, for all vectors $v$ in the space on which $A_j$ acts. Moreover, on two copies of $H$ we have
\[
 U^{(1)}U^{(2)}(\delta_i\otimes\delta_i\otimes v)
 =\sum_a \delta_a\otimes\delta_a\otimes U_{ai}v
\]
by the column relations, and the adjoint of $U^{(1)}U^{(2)}$ preserves the span of the vectors $\delta_i\otimes\delta_i\otimes v$ as well, by the row relations.

The embeddings are also compatible with the conditional expectations. For $k\geq 1$ and $x\in F_k\otimes R_j$ the basic construction in row $j$ gives
\begin{equation}\label{row-jones}
 e_k x e_k=E_{F_{k-1}\otimes R_j}(x)e_k,\qquad
 \tr(xe_k)=\tfrac1n\tr(x).
\end{equation}
The second identity implies that the map $y\mapsto ye_k$ is injective on $F_{k-1}\otimes R_j$. Since the embeddings preserve $e_k$, the first identity shows that the image of $E_{F_{k-1}\otimes R_{j-1}}(x)$ is the expectation onto $F_{k-1}\otimes R_j$ of the image of $x$, for $x\in F_k\otimes R_{j-1}$.

For $k\geq-1$ let $M_k$ be the weak closure of $\bigcup_jF_{k+1}\otimes R_j$ in the representation given by the trace. Thus $M_{-1}=N$ and $M_0=M$, and $N\subset M\subset M_1\subset\cdots$ is a tower of finite von Neumann algebras which contains the projections $e_k\in M_k$.

\subsection*{The transfer operators}
Let $k\geq1$. We identify $L^2(F_k)$ with $H^{\otimes k}$ as follows. For multi-indices $\mathbf a=(a_1,\ldots,a_h)$ and $\mathbf b=(b_1,\ldots,b_h)$ let $E_{\mathbf a,\mathbf b}=E_{a_1b_1}\otimes\cdots\otimes E_{a_hb_h}$ be the corresponding matrix unit of $F_{2h}$, and let $\overleftarrow{\mathbf b}=(b_h,\ldots,b_1)$. We identify the orthonormal basis of $L^2(F_k)$ formed by the normalized matrix units with the standard basis of $H^{\otimes k}$, which is indexed by the words of length $k$ in the points, by
\[
 \begin{array}{lll}
 n^{h/2}E_{\mathbf a,\mathbf b}&\longleftrightarrow (\mathbf a,\overleftarrow{\mathbf b})&\text{if }k=2h,\\[3pt]
 n^{(h+1)/2}E_{\mathbf a,\mathbf b}\otimes q_c&\longleftrightarrow(\mathbf a,c,\overleftarrow{\mathbf b})&\text{if }k=2h+1.
 \end{array}
\]
Let $U$ be a magic unitary over a matrix algebra $A$. By \eqref{vertical}, the embedding of $F_k$ in $F_k\otimes A$ defined by $U$ is given in these coordinates by the isometry
\begin{equation}\label{words}
 \iota_U\colon H^{\otimes k}\to H^{\otimes k}\otimes L^2(A),\qquad
 \iota_U(\delta_{i_1}\otimes\cdots\otimes\delta_{i_k})=\sum_{a_1,\ldots,a_k}\delta_{a_1}\otimes\cdots\otimes\delta_{a_k}\otimes U_{a_1 i_1}U_{a_2 i_2}\cdots U_{a_k i_k}.
\end{equation}
The reversed order of $\mathbf b$ comes from the adjoint in \eqref{vertical}. For $k=2h+1$, the two factors in the middle of the product for $k+1$ are in the same column, and their product is a single entry of $U$. For instance, for $k=3$ the image of $E_{i,i'}\otimes q_c$ is
\[
 \sum_{a,a',d} E_{a,a'}\otimes q_d\otimes U_{ai}U_{dc}U_{a'i'},
\]
in accordance with the order $(i,c,i')$ of the indices. We define the \emph{transfer operator} of $U$ on $H^{\otimes k}$ by
\begin{equation}\label{transfer}
 \cS_U=\iota_U^*(\,\cdot\otimes1),\qquad\text{that is,}\qquad \langle\cS_Ux,y\rangle=\langle x\otimes1,\iota_U(y)\rangle\quad\text{for }x,y\in H^{\otimes k}.
\end{equation}
It is a contraction. We say that $x\in H^{\otimes k}$ is \emph{fixed} by $U$ if $\iota_U(x)=x\otimes1$. In this case $\cS_U^*x=x$, hence also $\cS_Ux=x$, because a contraction and its adjoint have the same fixed vectors.

Now let $z\in N'\cap M_{k-1}$ and let $E_j$ denote the conditional expectation of $M_{k-1}$ onto $F_k\otimes R_j$. Since $E_j(z)$ commutes with $R_j$ and $R_j$ is a factor, we have
\begin{equation}\label{zj}
 E_j(z)=z_j\otimes 1\qquad\text{with }z_j\in F_k,\quad \|z_j\|_2\leq\|z\|_2.
\end{equation}
Since $E_{j-1}(z)$ is the expectation of $E_j(z)$ onto the image of $F_k\otimes R_{j-1}$ in $F_k\otimes R_j$, and since this image is described by the isometry $\iota_{U_j}$, we obtain
\begin{equation}\label{recursion}
 z_{j-1}=\cS_{U_j}z_j\qquad\text{for }j\geq1 .
\end{equation}

Let $\TLk_k\subset F_k$ be the unital algebra generated by the Jones projections $e_1,\ldots,e_{k-1}$, with $\TLk_1=\C 1$. Since the embeddings defined by magic unitaries preserve the Jones projections, every element of $\TLk_k$ is fixed by every magic unitary. Recall that the dimension of $\TLk_k$ is the Catalan number $\frac1{k+1}\binom{2k}{k}$, since $n\geq4$ \cite[\S2.4.1]{JMS}.

We now compute the transfer operators of the magic unitaries $\Umod_p$. By \eqref{diagonal-form}, for the basis \eqref{fourier} with the labels $g(f)\in\Gamma$,
\[
 \iota_{\Umod_p}(f_{r_1}\otimes\cdots\otimes f_{r_k})=f_{r_1}\otimes\cdots\otimes f_{r_k}\otimes\pi_p\big(g(f_{r_1})\cdots g(f_{r_k})\big).
\]
Hence $\cS_{\Umod_p}$ is diagonal in the basis of $H^{\otimes k}$ formed by these tensors, and its eigenvalue on $f_{r_1}\otimes\cdots\otimes f_{r_k}$ is the complex conjugate of $\tr\big(\pi_p(g(f_{r_1})\cdots g(f_{r_k}))\big)$. An element $g\neq1$ of $\Gamma=\mathrm{PSL}_2(\Z)$ is represented by an integral matrix different from $\pm I$, and hence its image in $G_p$ is nontrivial for all sufficiently large primes $p$. For fixed $k$ only finitely many elements of $\Gamma$ occur as products $g(f_{r_1})\cdots g(f_{r_k})$. By \eqref{characters} we conclude that
\begin{equation}\label{Pi}
 \lim_{p\to\infty}\|\cS_{\Umod_p}-\Pi\|=0,
\end{equation}
where $\Pi$ is the orthogonal projection of $H^{\otimes k}$ onto the span of the tensors $f_{r_1}\otimes\cdots\otimes f_{r_k}$ with $g(f_{r_1})\cdots g(f_{r_k})=1$ in $\Gamma$.

\subsection*{The quantum permutation group $S_5^+$}
Recall that $C(S_5^+)$ is the universal $C^*$-algebra generated by the entries of a $5\times5$ magic unitary $u=(u_{ab})$, and that $S_5^+$ is a compact quantum group with fundamental representation $u$ \cite{Ban}. We let $S_5^+$ act on the points $1,\ldots,5$ and extend $u$ to the $n\times n$ magic unitary $u_{\{1,\ldots,5\}}\oplus I$ over $C(S_5^+)$. Let
\[
 \Inv_k=\big\{x\in H^{\otimes k}:\ \iota_u(x)=x\otimes1\big\}
\]
be the space of invariant vectors of $S_5^+$ in $H^{\otimes k}$, where $\iota_u\colon H^{\otimes k}\to H^{\otimes k}\otimes C(S_5^+)$ is defined by the formula \eqref{words}. Every magic unitary $U$ over a matrix algebra $A$ of the form $U=V_{\{1,\ldots,5\}}\oplus I$ is the image of $u_{\{1,\ldots,5\}}\oplus I$ under a $*$-homomorphism of $C(S_5^+)$ into $A$. Hence every vector in $\Inv_k$ is fixed by every such $U$. In particular it is fixed by $\Umod_p$ and by $\Udih_\varphi$, and it belongs to the range of $\Pi$ by \eqref{Pi}.

\begin{lemma}\label{common}
Let $\varphi\in[0,\pi/2]$ and $x\in H^{\otimes k}$. Then
\[
 \|\Pi\,\cS_{\Udih_\varphi}x\|=\|x\|\qquad\text{if and only if}\qquad x\in\Inv_k.
\]
\end{lemma}
\begin{proof}
If $x\in\Inv_k$, then $\cS_{\Udih_\varphi}x=x$ and $\Pi x=x$. For the converse we use two facts.

First, the range of $\Pi$ is the space of invariant vectors of a quantum subgroup of $S_5^+$. Indeed, let $\Umod_\Gamma=U(s)_{\{1,2\}}\oplus U(t)_{\{3,4,5\}}\oplus I$ be the magic unitary over the group $C^*$-algebra $C^*(\Gamma)$ defined as in \eqref{block}, with $s,t\in C^*(\Gamma)$ in place of $\pi(s),\pi(t)$. Its entries generate $C^*(\Gamma)$, and it is of the form \eqref{diagonal-form} for the basis \eqref{fourier}, with $u_f=g(f)\in\Gamma$. Since the comultiplication of $C^*(\Gamma)$ maps $g$ to $g\otimes g$ for $g\in\Gamma$, the homomorphism of $C(S_5^+)$ onto $C^*(\Gamma)$ which maps $u$ to $\Umod_\Gamma$ preserves the comultiplication. It thus defines a quantum subgroup $\widehat\Gamma$ of $S_5^+$. A tensor $f_{r_1}\otimes\cdots\otimes f_{r_k}$ is mapped by $\iota_{\Umod_\Gamma}$ to the same tensor times $g(f_{r_1})\cdots g(f_{r_k})\in\Gamma$. As the elements of $\Gamma$ are linearly independent in $C^*(\Gamma)$, the space of invariant vectors of $\widehat\Gamma$ in $H^{\otimes k}$ is the range of $\Pi$.

Second, the range of $\cS_{\Udih_\varphi}$ consists of vectors which are fixed by the permutation operator $\sigma^{\otimes k}$ of $H^{\otimes k}$, where $\sigma=(1\,3)(4\,5)$. Indeed, by \eqref{Y-sigma} we have $YU_{ab}Y=U_{a,\sigma(b)}$ for $U=\Udih_\varphi$, hence
\[
 \tr\big(U_{a_1 i_1}\cdots U_{a_k i_k}\big)=\tr\big(YU_{a_1 i_1}Y\cdots YU_{a_k i_k}Y\big)=\tr\big(U_{a_1 \sigma(i_1)}\cdots U_{a_k \sigma(i_k)}\big).
\]
By \eqref{words} and \eqref{transfer} this means that $\cS_{\Udih_\varphi}^*\,\sigma^{\otimes k}=\cS_{\Udih_\varphi}^*$, that is, $\sigma^{\otimes k}\cS_{\Udih_\varphi}=\cS_{\Udih_\varphi}$.

Suppose now that $\|\Pi\,\cS_{\Udih_\varphi}x\|=\|x\|$, and put $y=\cS_{\Udih_\varphi}x$. Then $\|y\|=\|x\|$ and $\Pi y=y$. Thus $y$ is invariant under $\widehat\Gamma$ and under the permutation $\sigma$. The characters of $\Gamma$ map $\Umod_\Gamma$ to permutation matrices, among them the permutations $(1\,2)$ and $(3\,4\,5)$. Hence the quantum group generated by $\widehat\Gamma$ and $\sigma$ contains the permutations $(1\,2)$, $(3\,4\,5)$ and $\sigma$. These generate $S_5$, since $\sigma(1\,2)\sigma=(2\,3)$. This quantum group is not $S_5$ itself, since $C^*(\Gamma)$ is not commutative. By the maximality of $S_5$ in $S_5^+$ \cite[Theorem~7.10]{Ban}, the quantum subgroup $\widehat\Gamma$ and the permutation $\sigma$ topologically generate $S_5^+$ in the sense of \cite[Definition~2.9]{BCF}. By this definition, a vector which is invariant under $\widehat\Gamma$ and under $\sigma$ is invariant under $S_5^+$. Hence $y\in\Inv_k$. It follows that $\cS_{\Udih_\varphi}^*y=y$. Since $\cS_{\Udih_\varphi}$ is a contraction and $\|\cS_{\Udih_\varphi}x\|=\|x\|$, we have $\cS_{\Udih_\varphi}^*\cS_{\Udih_\varphi}x=x$. Therefore $x=\cS_{\Udih_\varphi}^*y=y\in\Inv_k$.
\end{proof}

For $1\leq\ell\leq n-4$ we denote by $\Inv_k^{(\ell)}$ the space of invariant vectors in $H^{\otimes k}$ of the quantum permutation group $S_5^+$ of the points $\ell,\ldots,\ell+4$, and by $\Pi^{(\ell)}$ the projection defined as $\Pi$ for these points. Lemma~\ref{common} holds for $\Inv_k^{(\ell)}$, $\Pi^{(\ell)}$ and $\Udih_{\varphi,\ell}$.

\begin{lemma}\label{intersection}
For every $k\geq1$ we have $\bigcap_{\ell=1}^{n-4}\Inv_k^{(\ell)}=\TLk_k$.
\end{lemma}

\begin{proof}
A vector in the intersection is invariant under the group $S_5$ of permutations of the points $\ell,\ldots,\ell+4$, for every $\ell$. These groups generate the group $S_n$ of all permutations of the points. Hence the vector is invariant under $S_n$ and under the quantum permutation group $S_5^+$ of the points $1,\ldots,5$. By \cite[Corollary~3.4]{BCF}, $S_n$ and this copy of $S_5^+$ topologically generate the quantum permutation group $S_n^+$. Hence the intersection is contained in the space of invariant vectors of $S_n^+$ in $H^{\otimes k}$. This space has a basis indexed by the noncrossing partitions of $k$ points \cite[Theorem~3.2]{BCF}, so its dimension is the Catalan number $\frac1{k+1}\binom{2k}{k}$. On the other hand, the computation which shows that the embeddings preserve the Jones projections uses only the relations of Definition~\ref{def-magic}. It applies to the magic unitary $u$ over $C(S_5^+)$ and shows that $\TLk_k\subset\Inv_k^{(\ell)}$ for every $\ell$. Since $\TLk_k$ has the same dimension, the lemma follows.
\end{proof}

\subsection*{Proof of Proposition~\ref{planar}}
Fix $k\geq1$. We first show that $N'\cap M_{k-1}=\TLk_k$.

By a \emph{passage} we mean $2(n-4)$ consecutive rows $2m-1,2m$ of \eqref{grid} with $\ell_m=1,\ldots,n-4$. Consider the operators
\[
 \Pi^{(1)}\cS_{\Udih_{\varphi_1,1}}\,\Pi^{(2)}\cS_{\Udih_{\varphi_2,2}}\cdots\Pi^{(n-4)}\cS_{\Udih_{\varphi_{n-4},n-4}},\qquad \varphi_1,\ldots,\varphi_{n-4}\in[0,\pi/2].
\]
Each factor is a contraction which fixes the elements of $\TLk_k$, and the same holds for the adjoints. Thus $\TLk_k^\perp$ is invariant under these operators. We claim that their norms on $\TLk_k^\perp$ are strictly less than $1$. Otherwise there is a unit vector $x\in\TLk_k^\perp$ whose norm is preserved by the product. Applying Lemma~\ref{common} to the factors, starting from the right, we see successively that $x\in\Inv_k^{(\ell)}$, and hence that $x$ is fixed by $\Pi^{(\ell)}\cS_{\Udih_{\varphi_\ell,\ell}}$, for $\ell=n-4,\ldots,1$. By Lemma~\ref{intersection} this implies $x\in\TLk_k$, a contradiction. Since the operators depend continuously on $(\varphi_1,\ldots,\varphi_{n-4})\in[0,\pi/2]^{n-4}$, their norms on $\TLk_k^\perp$ are bounded by a constant less than $1$. By \eqref{Pi} and since $p_m\to\infty$, there is a constant $c_k<1$ such that for every passage which is sufficiently far down in \eqref{grid}, the product of the transfer operators $\cS_{U_j}$ over the rows $j$ of the passage, in increasing order of $j$, has norm at most $c_k$ on $\TLk_k^\perp$.

Let $z\in N'\cap M_{k-1}$ and let $z_j\in F_k$ be as in \eqref{zj}. Fix $i\geq0$. If the rows $i+1,\ldots,j$ contain $q$ such passages, then \eqref{recursion} gives
\[
 \dist_2(z_i,\TLk_k)\leq c_k^q\,\|z_j\|_2\leq c_k^q\,\|z\|_2 ,
\]
because the transfer operators are contractions which fix the elements of $\TLk_k$. Letting $j\to\infty$ we get $z_i\in\TLk_k$. Since the elements of $\TLk_k$ are fixed by the embeddings, this means that $E_i(z)\in\TLk_k\subset M_{k-1}$ for every $i$. As $E_i(z)\to z$ in $L^2$, we conclude that $z\in\TLk_k$. Conversely, $\TLk_k$ commutes with every $R_j$. Hence
\[
 N'\cap M_{k-1}=\TLk_k=\operatorname{Alg}(1,e_1,\ldots,e_{k-1})\qquad\text{for all }k\geq 1 .
\]

For $k=1$ this gives $N'\cap M=\C$. Thus $M$ is a factor, and $[M:N]=n$ by \eqref{basis}. Next we show that $M_k$ is the basic construction of $M_{k-2}\subset M_{k-1}$ with Jones projection $e_k$, for all $k\geq1$. By induction we may assume that $M_{k-2}\subset M_{k-1}$ are $\mathrm{II}_1$ factors with index $n$. The relations \eqref{row-jones} hold in each row and the embeddings are compatible with the expectations. Therefore $e_kxe_k=E_{M_{k-2}}(x)e_k$ and $\tr(xe_k)=n^{-1}\tr(x)$ for $x\in M_{k-1}$. Moreover, $M_k$ is generated by $M_{k-1}$ and $e_k$, since this holds in each row. Let $\langle M_{k-1},f\rangle$ be the basic construction of $M_{k-2}\subset M_{k-1}$, with Jones projection $f$. It is a $\mathrm{II}_1$ factor which is spanned by the elements $xfy$ with $x,y\in M_{k-1}$, and its trace satisfies $\tr(xf)=n^{-1}\tr(x)$ for $x\in M_{k-1}$. The relations above show that
\[
 \sum_ix_ify_i\longmapsto\sum_ix_ie_ky_i,\qquad x_i,y_i\in M_{k-1},
\]
is a well defined trace preserving $*$-homomorphism of $\langle M_{k-1},f\rangle$ into $M_k$. It is unital, because it maps $1$ to a projection of trace $1$. Hence it is the identity on $M_{k-1}$, and it maps $f$ to $e_k$. Its image is a von Neumann algebra which contains $M_{k-1}$ and $e_k$, so it is $M_k$. Thus $(M_k)_{k\geq-1}$ is the Jones tower of $N\subset M$, and the principal graph of $N\subset M$ is $A_\infty$.

Finally, $\dim(M'\cap M_k)=\dim(N'\cap M_{k-1})$ for every subfactor of finite index, by Frobenius reciprocity (see for instance \cite{Bi97}). Since $M'\cap M_k$ contains the algebra generated by $1,e_2,\ldots,e_k$, which has the same dimension as $\TLk_k$, the two algebras are equal. Hence the standard invariant of $N\subset M$ is $\TL(\sqrt n)$. \qed

\section{Proofs of Theorems~\ref{main} and~\ref{compact}}\label{finish}

Throughout this section $N\subset M$ is the inclusion associated with the sequence of magic unitaries \eqref{sequence}, for rotation parameters $\varphi_m$ which will be specified below, and
\[
 \gamma=\frac{\kappa^2}{48n},\qquad \varepsilon_n=\frac{\gamma}{10}=\frac{\kappa^2}{480n},
\]
where $\kappa$ is the constant in \eqref{expansion}. We denote by $Z_m$ the matrix $Z$ in the tensor factor $A_{2m}=M_2(\C)$ of $N$, and we put $d_m=2(1-\cos\varphi_m)/n$.

\begin{lemma}\label{gap}
Suppose that $d_m\leq\gamma/10$ for all $m\geq1$. Then, with the notation of \eqref{new-summands},
\[
 \Delta|_{\cH_{2m-1}}\geq\gamma I,\qquad
 \Delta|_{\cH_{2m}}\geq d_m I,\qquad \Delta Z_m=d_mZ_m\qquad\text{for all }m\geq1.
\]
Moreover, $\langle\Delta\eta,\eta\rangle\geq d_m\|z\|_2^2+\tfrac12\langle\Delta z,z\rangle+\tfrac\gamma8(\|x\|_2^2+\|y\|_2^2)$ for $\eta=z\otimes Z+x\otimes X+y\otimes Y\in\cH_{2m}$ with $z,x,y\in L^2(R_{2m-1})$.
\end{lemma}

\begin{proof}
By Lemma~\ref{compression}(2), $\Delta$ agrees with $\Delta_{W_j}$ on $L^2(R_j)$.
Put $W_0=I$. Passing from $W_{j-1}$ to $W_j=U_jW_{j-1}$ replaces $K(W_{j-1})$ by $K(W_{j-1})^{U_j}=K(W_j)$.
Since $p_m-1\geq4\dim_\C R_{2m-2}$, Proposition~\ref{both} applied to $K(W_{2m-2})$ gives
the bound on $\cH_{2m-1}$ and the twisted bound
$\Delta^{\sigma_{\ell_m}}_{W_{2m-1}}\geq\gamma I$ on $L^2(R_{2m-1})$.
As $\gamma\leq1/n$, Lemma~\ref{lastrow} applied to $K(W_{2m-1})$ gives both estimates on
$\cH_{2m}$. The eigenvector identity follows from \eqref{three}.
\end{proof}

\begin{proof}[Proof of Theorem~\ref{main}]
Given $0<\beta<\varepsilon_n$, choose $\varphi$ with $2(1-\cos\varphi)/n=\beta$ and put $\varphi_m=\varphi$ for all $m$. By Proposition~\ref{planar}, $N\subset M$ is an irreducible subfactor of the hyperfinite $\mathrm{II}_1$ factor with index $n$ and principal graph $A_\infty$. By Lemma~\ref{gap} and \eqref{new-summands}, since $\gamma\geq\beta$,
\begin{equation}\label{sharp}
 \Delta\geq\beta I\quad\text{on } L^2_0(N),\qquad
 \Delta Z_m=\beta Z_m\quad\text{for all }m\geq1 .
\end{equation}

Let $Q$ be either $\C$ or a $\mathrm{II}_1$ factor, and let $T_Q$ be the angle operator \eqref{angle-op} of $N\bt Q\subset M\bt Q$. The elements $m_i\otimes1$ form an orthonormal basis of $M\bt Q$ over $N\bt Q$. Hence the proof of Lemma~\ref{compression}(3), with $p_i\otimes1$ in place of $p_i$, shows that
\begin{equation}\label{TQ}
 T_Q\big((x_j)_\omega\big)=\big((\Delta\otimes I)x_j\big)_\omega\qquad\text{for }(x_j)_\omega\in (N\bt Q)_\omega.
\end{equation}
The algebra $1\otimes Q_\omega$ is contained in $(N\bt Q)_\omega\cap(M\bt Q)_\omega$. The conditional expectation of $N\bt Q$ onto $1\otimes Q$, applied in each coordinate, maps $(N\bt Q)_\omega$ into $1\otimes Q_\omega$, since it is a bimodule map over $1\otimes Q$. Hence it is the conditional expectation of $(N\bt Q)_\omega$ onto $1\otimes Q_\omega$. Let $x\in(N\bt Q)_\omega$ be orthogonal to $1\otimes Q_\omega$. Subtracting the expectations onto $1\otimes Q$, we can represent $x$ by a sequence $(x_j)$ with $E_{1\otimes Q}(x_j)=0$, that is, with $x_j\in L^2_0(N)\otimes L^2(Q)$. By \eqref{TQ} and \eqref{sharp},
\[
 \langle T_Q x,x\rangle=\lim_{j\to\omega}
 \langle(\Delta\otimes I)x_j,x_j\rangle\geq\beta\|x\|_2^2 .
\]
Since the kernel of $T_Q$ is $L^2\big((N\bt Q)_\omega\cap(M\bt Q)_\omega\big)$ by Lemma~\ref{kernel}, this shows that
\begin{equation}\label{relative}
 (M\bt Q)'\cap(N\bt Q)^\omega=(N\bt Q)_\omega\cap(M\bt Q)_\omega=1\otimes Q_\omega ,
\end{equation}
and that $\sin^2\theta_\omega(N\bt Q\subset M\bt Q)\geq\beta$.

For fixed $i$ the elements $Z_m\otimes 1$ commute with $R_i\otimes Q$ for all large $m$. Hence $(Z_m\otimes1)_\omega$ is a unitary in $(N\bt Q)_\omega$. It is orthogonal to $1\otimes Q_\omega$, and by \eqref{TQ} and \eqref{sharp} it is an eigenvector of $T_Q$ with eigenvalue $\beta$. Therefore
\[
 \sin^2\theta_\omega(N\bt Q\subset M\bt Q)=\beta .
\]
We let $N_\beta\subset R$ be the inclusion $N\subset M$. The last assertion of the theorem follows from Proposition~\ref{stable}.
\end{proof}

\begin{proof}[Proof of Corollary~\ref{split}]
For $Q=\C$, \eqref{relative} gives $M'\cap N^\omega=\C$. For $Q=R$ it shows that the relative central sequence algebra of $N\bt R\subset M\bt R$ is $1\otimes R_\omega\neq\C$. Since this algebra is an isomorphism invariant of the inclusion, the two inclusions are not isomorphic. Tensoring by $R$ changes neither the index nor the standard invariant, and the remaining assertion of (2) is contained in Theorem~\ref{main}.
\end{proof}

\begin{proof}[Proof of Theorem~\ref{compact}]
Choose a sequence $(\theta_m)$ in $K$ such that every point of $K$ is the limit of a subsequence, and choose the rotation parameters so that $d_m=\sin^2\theta_m$. Then $\alpha\leq d_m<3\alpha/2\leq\varepsilon_n=\gamma/10$. By Lemma~\ref{gap} we have $\Delta\geq \alpha I$ on $L^2_0(N)$ and $\Delta Z_m=d_m Z_m$. A vector $\eta=z\otimes Z+x\otimes X+y\otimes Y$ in $\cH_{2m}$ is orthogonal to $Z_m$ if and only if $\tr(z)=0$. In this case $\langle\Delta z,z\rangle\geq\alpha\|z\|_2^2$, and Lemma~\ref{gap} gives $\langle\Delta\eta,\eta\rangle\geq(d_m+\alpha/2)\|z\|_2^2+\tfrac\gamma8(\|x\|_2^2+\|y\|_2^2)\geq\tfrac{3\alpha}2\|\eta\|_2^2$. Since also $\gamma\geq3\alpha/2$, it follows that $\Delta\geq(3\alpha/2)I$ on the orthogonal complement of the vectors $Z_m$, $m\geq1$, in $L^2_0(N)$. Hence the spectrum of $\Delta$ on $L^2_0(N)$ is contained in the closed set
\[
 \Sigma_K=\{\sin^2\theta:\theta\in K\}\cup[3\alpha/2,1].
\]

Let $Q$ be $\C$ or a $\mathrm{II}_1$ factor, and let $T_Q$ be as in the proof of Theorem~\ref{main}. By that proof, the relative central sequence algebra of $N\bt Q\subset M\bt Q$ is $1\otimes Q_\omega$, and every $x\in(N\bt Q)_\omega$ which is orthogonal to $1\otimes Q_\omega$ is represented by a sequence $(x_j)$ in $L^2_0(N)\otimes L^2(Q)$. For real $\lambda$ we have $\|((\Delta\otimes I)-\lambda)x_j\|_2\geq\dist(\lambda,\Sigma_K)\|x_j\|_2$, and therefore $\|(T_Q-\lambda)x\|_2\geq\dist(\lambda,\Sigma_K)\|x\|_2$ by \eqref{TQ}. Hence the spectrum of $T_Q$ on the orthogonal complement of $L^2(1\otimes Q_\omega)$ in $L^2((N\bt Q)_\omega)$ is contained in $\Sigma_K$. Conversely, for $\theta\in K$ choose $m_1<m_2<\cdots$ with $\theta_{m_i}\to\theta$. Then $(Z_{m_i}\otimes 1)_{i\to\omega}$ is an eigenvector of $T_Q$ with eigenvalue $\sin^2\theta$, which is orthogonal to $1\otimes Q_\omega$. By Definition~\ref{def-angles} this proves that $\Theta_\omega(N\bt Q\subset M\bt Q)\cap[0,\theta_+)=K$. By Proposition~\ref{planar}, the inclusion $N\subset M$ has the required properties.
\end{proof}

\section{Chains of intermediate subfactors}\label{chains}

In this section we prove Theorem~\ref{fc}. Let $b\geq2$, let $n_1,\ldots,n_b\geq5$ be integers and $n=n_1\cdots n_b$. The idea is the following. Suppose that $b=2$ and arrange the $n=n_1n_2$ points in $n_1$ rows of $n_2$ points each. We use the magic unitaries of Section~\ref{tower-section} on the points of each row, and also on the set of the $n_1$ rows, where the same magic unitary acts on all the columns. Then the functions which are constant on each row of points are preserved by the embeddings \eqref{alpha-intro}, and they give an intermediate subfactor.

\subsection*{The construction}
For an integer $m\geq1$ let $[m]=\{1,\ldots,m\}$. We take as the set of points the set
\[
 X=[n_1]\times\cdots\times[n_b]
\]
of words $w=(w_1,\ldots,w_b)$, and we call $w_i$ the $i$th letter of $w$. Thus $D$ is the algebra of functions on $X$, with minimal projections $q_w$, $w\in X$, and $H=\ell^2(X)$. For $0\leq i\leq b$ let $X_{\leq i}=[n_1]\times\cdots\times[n_i]$. For $u\in X_{\leq i}$ let $X_u\subset X$ be the set of words which begin with $u$, and let $q_u=\sum_{w\in X_u}q_w$. The projections $q_u$, $u\in X_{\leq i}$, span the algebra $D_{\leq i}$ of the functions on $X$ which depend only on the first $i$ letters, and
\[
 \C=D_{\leq 0}\subset D_{\leq1}\subset\cdots\subset D_{\leq b}=D,\qquad\dim D_{\leq i}=n_1\cdots n_i .
\]

A \emph{site} is a triple $(i,u,\ell)$ with $1\leq i\leq b$, $u\in X_{\leq i-1}$ and $1\leq\ell\leq n_i-4$. Let $V=(V_{cd})_{c,d=1}^5$ be a $5\times5$ magic unitary over a matrix algebra $A$, and let $\widetilde V=V_{\{\ell,\ldots,\ell+4\}}\oplus I$ be the corresponding $n_i\times n_i$ magic unitary indexed by $[n_i]$. We define the magic unitary $V^{(i,u,\ell)}$ over $A$, indexed by $X$, by
\begin{equation}\label{site-unitary}
 \big(V^{(i,u,\ell)}\big)_{w',w}=
 \begin{cases}
 \widetilde V_{w'_i,w_i}&\text{if }w,w'\in X_u\text{ and }w'_k=w_k\text{ for all }k\neq i,\\
 \delta_{w',w}&\text{otherwise.}
 \end{cases}
\end{equation}
In other words, $V^{(i,u,\ell)}$ acts by $\widetilde V$ on the $i$th letter of the words which begin with $u$, and it is the identity on the other words. In the notation of the introduction,
\begin{equation}\label{copies}
 V^{(i,u,\ell)}=\bigoplus_{v}V_{S_v}\oplus I,\qquad S_v=\{(u,a,v):\ \ell\leq a\leq\ell+4\},
\end{equation}
where $v$ runs through $[n_{i+1}]\times\cdots\times[n_b]$. Thus $V^{(i,u,\ell)}$ consists of
\[
 c(i)=n_{i+1}\cdots n_b
\]
copies of $V$, which act on the disjoint sets $S_v$ of five points and have the same entries.

Fix a periodic sequence $s_1,s_2,\ldots$ of sites in which every site occurs. In the construction of Section~\ref{construction} we now use the magic unitaries
\begin{equation}\label{chain-sequence}
 U_{2m-1}=\big(\Umod_{p_m}\big)^{s_m}\quad\text{over }A_{2m-1}=M_{p_m}(\C),\qquad
 U_{2m}=\big(\Udih_{\varphi_m}\big)^{s_m}\quad\text{over }A_{2m}=M_2(\C),
\end{equation}
where $\Umod_p$ and $\Udih_\varphi$ are regarded as $5\times5$ magic unitaries, $p_m$ is a prime with $p_m-1\geq4\dim_\C R_{2m-2}$, and $\varphi_m\in[0,\pi/2]$. Let $N\subset M$ be the resulting inclusion.

\begin{lemma}\label{chain-lemma}
Let $U=V^{(i,u,\ell)}$ be as in \eqref{site-unitary}. Then $\alpha_U$ maps $D_{\leq h}$ into $D_{\leq h}\otimes A$ for $0\leq h\leq b$, and $D_{\leq h}\otimes A$ is spanned by $\alpha_U(D_{\leq h})(1\otimes A)$.
\end{lemma}

\begin{proof}
Let $u'\in X_{\leq h}$. If $h\geq i$ and $u'=(u,a,v')$ begins with $u$, then \eqref{alpha-intro} and \eqref{site-unitary} give $\alpha_U(q_{u'})=\sum_{a'}q_{(u,a',v')}\otimes\widetilde V_{a'a}$. If $h<i$ and $u$ begins with $u'$, then $\alpha_U(q_u)=q_u\otimes1$ by the row relations of $\widetilde V$, and $\alpha_U(q_w)=q_w\otimes1$ for the words $w$ which do not begin with $u$. Hence $\alpha_U(q_{u'})=q_{u'}\otimes1$. In the remaining cases no word in $X_{u'}$ begins with $u$, and again $\alpha_U(q_{u'})=q_{u'}\otimes1$. Thus the restriction of $\alpha_U$ to $D_{\leq h}$ is the homomorphism defined by a magic unitary indexed by $X_{\leq h}$, and the last assertion follows as in \eqref{nondegenerate}.
\end{proof}

By Lemma~\ref{chain-lemma} the algebras $D_{\leq h}\otimes R_j$, $j\geq0$, form an increasing sequence, for each $0\leq h\leq b$. Let $P_h$ be its weak closure in $M$. Then
\[
 N=P_0\subset P_1\subset\cdots\subset P_b=M .
\]
The images $p_u\in P_h$ of the projections $q_u\in D_{\leq h}=D_{\leq h}\otimes R_0$, $u\in X_{\leq h}$, satisfy $E_N(p_u)=(n_1\cdots n_h)^{-1}$ and $P_h=\sum_up_uN$. As in \eqref{basis}, the elements $(n_1\cdots n_h)^{1/2}p_u$ form an orthonormal basis of $P_h$ over $N$. Hence
\begin{equation}\label{chain-index}
 [P_h:N]=n_1\cdots n_h\qquad\text{if $P_h$ is a factor.}
\end{equation}

\subsection*{The angle}
We extend the estimates of Sections~\ref{last} and~\ref{exp} to the magic unitaries \eqref{chain-sequence}. Let $s=(i,u,\ell)$ be a site, let $c=c(i)$, and let $\sigma_s$ be the permutation of $X$ which acts as $(1\,3)(4\,5)$ on each of the sets $S_v$ in \eqref{copies}, identified with $\{1,\ldots,5\}$ by the increasing order of the $i$th letter, and which fixes the other points.

\begin{lemma}\label{chain-estimates}
Let $W$ be a magic unitary over a matrix algebra $R_*$, indexed by $X$, and let $s$ be a site.
\begin{enumerate}
\item If $p$ is a prime with $p-1\geq4\dim_\C R_*$, then $U=(\Umod_p)^{s}$ satisfies $\Delta_{UW}\geq\gamma I$ on $L^2(R_*)\otimes M_p(\C)^\circ$ and $\Delta^{\sigma_s}_{UW}\geq\gamma I$ on $L^2(R_*)\otimes L^2(M_p(\C))$, where $\gamma=\kappa^2/(48n)$.
\item Let $U=(\Udih_\varphi)^s$ and put $d=2c(1-\cos\varphi)/n$. Suppose that
$\Delta^{\sigma_s}_W\geq\gamma I$ on $L^2(R_*)$, where $0<\gamma\leq1/n$, and $d\leq\gamma/10$.
Then \eqref{cost} holds with $\Delta_W$ and $\Delta_{UW}$ in place of $\Delta(K)$ and
$\Delta(K^U)$, respectively. Moreover, $\Delta_{UW}(1\otimes Z)=d(1\otimes Z)$.
\end{enumerate}
\end{lemma}

\begin{proof}
Group the words by their suffix $v$ following the $i$th letter. For each of the $c$ suffixes
we have a copy of $X_{\leq i}$, of size $m=n/c$. On each copy $U$ acts by the same magic
unitary $V$, which fixes every point outside the selected five. Label the latter $1,\ldots,5$.
Average the $c$ principal submatrices of $K(W)$ indexed by these copies, putting
\[
 K_{ab}=\frac1c\sum_v K(W)_{(a,v),(b,v)},\qquad a,b\in X_{\leq i}.
\]
Then $K$ satisfies \eqref{matrix-sums} on $L^2(R_*)$. Since $U$ preserves the suffix,
\eqref{matrix-update} shows that the same average for $K(UW)$ is $K^V$. Thus
\[
 \Delta_W=\Delta(K),\qquad \Delta_W^{\sigma_s}=\Delta^\sigma(K),\qquad
 \Delta_{UW}=\Delta(K^V),\qquad \Delta_{UW}^{\sigma_s}=\Delta^\sigma(K^V).
\]
Proposition~\ref{both} with $m$ points gives (1), since $\kappa^2/(48m)\geq\kappa^2/(48n)$.
For (2) apply Lemma~\ref{lastrow} with $m$ points, noting that $\gamma\leq1/m$ and
$d=2(1-\cos\varphi)/m$. The eigenvector assertion follows from $1\in\ker\Delta_W$ and the
observation following that lemma.
\end{proof}

Now let $0<\beta<\varepsilon_n$, and choose the rotation parameters in \eqref{chain-sequence} such that
\[
 \frac{2c(i_m)(1-\cos\varphi_m)}{n}=\beta\qquad\text{for all }m\geq1,
\]
where $s_m=(i_m,u_m,\ell_m)$. As in Lemma~\ref{gap}, Lemma~\ref{chain-estimates} implies that $\Delta\geq\gamma I$ on $\cH_{2m-1}$, that $\Delta\geq\beta I$ on $\cH_{2m}$, and that $\Delta Z_m=\beta Z_m$. Thus \eqref{sharp} holds. The proof of Theorem~\ref{main} in Section~\ref{finish}, which uses only \eqref{sharp} and Lemma~\ref{compression}, shows that if $M$ is a factor, then
\begin{equation}\label{chain-angle}
 \sin^2\theta_\omega(N\bt Q\subset M\bt Q)=\beta
\end{equation}
for every free ultrafilter $\omega$, where $Q$ is $\C$ or any $\mathrm{II}_1$ factor.

\subsection*{The relative commutants}
We use the notation of Section~\ref{tower-section}, with $H=\ell^2(X)$. Thus $H^{\otimes k}$ is the space of functions on $X^k$. For a finite ordered set $J$ and $m\geq1$ let $\ell^2([m]^J)$ be the space of functions on the set $[m]^J$ of maps $a\colon J\to[m]$. For a partition $\nu$ of $J$ let $\one_\nu^{(m)}\in\ell^2([m]^J)$ be the characteristic function of the set of maps which are constant on each block of $\nu$. Let $NC(J)$ be the set of noncrossing partitions of $J$. If $m\geq4$, the functions $\one^{(m)}_\nu$, $\nu\in NC(J)$, are linearly independent \cite[Theorem~3.2]{BCF}.

Let $1\leq i\leq b$ and $u\in X_{\leq i-1}$. For $\mathbf w=(w^{(1)},\ldots,w^{(k)})\in X^k$ let $J_u(\mathbf w)$ be the set of positions $j\in\{1,\ldots,k\}$ such that $w^{(j)}$ begins with $u$. For a map $a\colon J_u(\mathbf w)\to[n_i]$ let $\mathbf w[a]\in X^k$ be obtained from $\mathbf w$ by replacing the $i$th letter of $w^{(j)}$ by $a(j)$, for all $j\in J_u(\mathbf w)$. We denote by $\cW_k$ the space of all $x\in H^{\otimes k}$ with the following property: for all $i$, $u$ and $\mathbf w$ as above, the function
\begin{equation}\label{slice}
 a\longmapsto x(\mathbf w[a]),\qquad a\in[n_i]^{J_u(\mathbf w)},
\end{equation}
is a linear combination of the functions $\one^{(n_i)}_\nu$ with $\nu\in NC(J_u(\mathbf w))$.

\begin{lemma}\label{chain-commutant}
For every $k\geq1$ we have $N'\cap M_{k-1}=\cW_k$, where $H^{\otimes k}$ is identified with $L^2(F_k)$ and $F_k=F_k\otimes R_0$ is regarded as a subalgebra of $M_{k-1}$.
\end{lemma}

\begin{proof}
Let $s=(i,u,\ell)$ be a site and let $U=V^{s}$ be as in \eqref{site-unitary}. We say that $\mathbf w,\mathbf w'\in X^k$ are equivalent if $\mathbf w'=\mathbf w[a]$ for some $a$. Then $J_u(\mathbf w)=J_u(\mathbf w')$, and $H^{\otimes k}$ is the orthogonal sum of the spaces of functions supported on the equivalence classes. By \eqref{slice}, the space of functions on the class of $\mathbf w$ is identified with $\ell^2([n_i]^{J})=\ell^2([n_i])^{\otimes J}$, where $J=J_u(\mathbf w)$. By \eqref{words} and \eqref{site-unitary}, each of these spaces is invariant under $\iota_U$ and $\cS_U$, and the restrictions of $\iota_U$ and $\cS_U$ to it are the corresponding maps for the magic unitary $\widetilde V$, indexed by $[n_i]$, on $\ell^2([n_i])^{\otimes J}$. Here we use that the factors of the product in \eqref{words} which belong to the positions outside $J$ are scalars.

We can therefore apply the results of Section~\ref{tower-section} on each of these spaces, with $[n_i]$ as the set of points and $J$ as the set of positions. Let $\cW_k^{s}$ be the space of all $x\in H^{\otimes k}$ such that for all $\mathbf w$ the function \eqref{slice} is invariant under the quantum permutation group $S_5^+$ of the points $\ell,\ldots,\ell+4$ of $[n_i]$. Then the vectors in $\cW_k^s$ are fixed by $(\Umod_p)^s$ and $(\Udih_\varphi)^s$. The transfer operators of $(\Umod_p)^s$ converge in norm to a projection $\Pi^s$ as $p\to\infty$, and by Lemma~\ref{common}, $\|\Pi^s\cS_{(\Udih_\varphi)^s}x\|=\|x\|$ if and only if $x\in\cW_k^s$. By the proof of Lemma~\ref{intersection}, the intersection of the spaces $\cW^{(i,u,\ell)}_k$ over $1\leq\ell\leq n_i-4$ is the space of all $x$ such that the functions \eqref{slice} are invariant under the quantum permutation group $S_{n_i}^+$ of $[n_i]$, that is, such that they are linear combinations of the functions $\one^{(n_i)}_\nu$, $\nu\in NC(J_u(\mathbf w))$ \cite[Theorem~3.2]{BCF}. Hence
\[
 \bigcap_{s}\cW_k^{s}=\cW_k ,
\]
where the intersection is over all sites.

Every vector in $\cW_k$ is fixed by all the magic unitaries $U_j$ of \eqref{chain-sequence}. The argument in the proof of Proposition~\ref{planar}, with $\cW_k$ in place of $\TLk_k$ and with a period of the sequence $(s_m)$ in place of a passage, shows that $z_i\in\cW_k$ for every $z\in N'\cap M_{k-1}$ and every $i\geq0$, where $z_i$ is defined by \eqref{zj}. As in that proof it follows that $N'\cap M_{k-1}\subset\cW_k$. Conversely, let $x\in\cW_k$. Since $x$ is fixed by every $U_j$, its image in $F_k\otimes R_j$ is $x\otimes1$ for every $j$. Hence $x$ commutes with every $R_j$, and $x\in N'\cap M_{k-1}$.
\end{proof}

We write $\nu'\leq\nu$ if the partition $\nu'$ is a refinement of $\nu$. We identify $H^{\otimes k}=\ell^2(X^k)$ with $\ell^2([n_1]^k)\otimes\cdots\otimes\ell^2([n_b]^k)$, by collecting the $i$th letters of the $k$ words.

\begin{lemma}\label{nested-lemma}
The vectors
\begin{equation}\label{nested}
 \one_{\nu_1}^{(n_1)}\otimes\cdots\otimes \one_{\nu_b}^{(n_b)},\qquad
 \nu_1,\ldots,\nu_b\in NC(\{1,\ldots,k\}),\quad\nu_b\leq\nu_{b-1}\leq\cdots\leq\nu_1,
\end{equation}
form a basis of $\cW_k$.
\end{lemma}

\begin{proof}
The vectors \eqref{nested} are linearly independent, since the vectors $\one_\nu^{(n_i)}$, $\nu\in NC(\{1,\ldots,k\})$, are linearly independent for each $i$. We prove by induction on $b$ that they span $\cW_k$. More precisely, the definition of $\cW_k$ and the statement of the lemma make sense for any finite ordered set $\Omega$ of positions in place of $\{1,\ldots,k\}$, and we prove the statement in this generality. For $b=1$ it holds by the definition of $\cW_k$.

Let $b\geq2$. For a finite ordered set $\Omega$ let $\cW'(\Omega)$ be the space defined as $\cW_k$, for the integers $n_2,\ldots,n_b$ and the set of positions $\Omega$, with $\cW'(\emptyset)=\C$. By the induction hypothesis it is spanned by the vectors $\one^{(n_2)}_{\nu_2}\otimes\cdots\otimes\one^{(n_b)}_{\nu_b}$ with $\nu_b\leq\cdots\leq\nu_2$ in $NC(\Omega)$. We shall use the following consequence. If $\vartheta$ is a noncrossing partition of $\Omega$, then
\begin{equation}\label{combine}
 \bigotimes_{B\in\vartheta}\cW'(B)\subset\cW'(\Omega).
\end{equation}
Indeed, noncrossing partitions of the blocks of $\vartheta$ form together a noncrossing partition of $\Omega$, and the tensor product of the corresponding vectors $\one_\nu$ is the vector $\one_\nu$ of this partition.

Let $x\in\ell^2(X^k)$. For $j\in[n_1]^k$ let $x(j)\in\ell^2([n_2]^k)\otimes\cdots\otimes\ell^2([n_b]^k)$ be the function obtained from $x$ by fixing the first letters of the $k$ words to be $j(1),\ldots,j(k)$. The conditions which define $\cW_k$ are of two kinds. The condition for $i=1$ says that
\begin{equation}\label{first-letter}
 x=\sum_{\nu\in NC(\{1,\ldots,k\})}\one^{(n_1)}_\nu\otimes x_\nu
\end{equation}
for some $x_\nu\in\ell^2([n_2]^k)\otimes\cdots\otimes\ell^2([n_b]^k)$, which are uniquely determined. The conditions for $i\geq2$ and for the words $u$ with first letter $a\in[n_1]$ concern only the positions in $j^{-1}(a)$. Together they say that
\begin{equation}\label{other-letters}
 x(j)\in\bigotimes_{a\in[n_1]}\cW'(j^{-1}(a))\qquad\text{for all }j\in[n_1]^k .
\end{equation}

Suppose first that $x$ is one of the vectors \eqref{nested}. Then \eqref{first-letter} holds. If $j$ is not constant on the blocks of $\nu_1$, then $x(j)=0$. Otherwise each set $j^{-1}(a)$ is a union of blocks of $\nu_1$, hence of blocks of $\nu_i$ for all $i\geq2$, and $x(j)=\one^{(n_2)}_{\nu_2}\otimes\cdots\otimes\one^{(n_b)}_{\nu_b}$ is the tensor product over $a$ of the corresponding vectors for the restrictions of $\nu_2,\ldots,\nu_b$ to $j^{-1}(a)$. Thus \eqref{other-letters} holds, and $x\in\cW_k$.

Conversely, let $x\in\cW_k$, and write $x$ as in \eqref{first-letter}. We claim that
\begin{equation}\label{claim-nu}
 x_\nu\in\bigotimes_{B\in\nu}\cW'(B)\qquad\text{for all }\nu\in NC(\{1,\ldots,k\}).
\end{equation}
By the induction hypothesis this implies that $x$ is a linear combination of the vectors \eqref{nested}. We prove \eqref{claim-nu} by induction on $\nu$ with respect to refinement. Thus let $\nu$ be given, and suppose that \eqref{claim-nu} holds for all proper refinements of $\nu$ in $NC(\{1,\ldots,k\})$. Fix a block $B$ of $\nu$ and let $B^c$ be its complement. For $j'\in[n_1-1]^{B^c}$ let $j\in[n_1]^k$ be equal to $n_1$ on $B$ and to $j'$ on $B^c$. Since $\one^{(n_1)}_\vartheta(j)=0$ if $\vartheta$ has a block which meets both $B$ and $B^c$, \eqref{first-letter} gives
\[
 x(j)=\sum_{\nu'\in NC(B^c)}\one_{\nu'}^{(n_1-1)}(j')\,y_{\nu'},\qquad y_{\nu'}=\sum_{\vartheta}x_{\vartheta\cup\nu'},
\]
where $\vartheta$ runs through the partitions of $B$ such that $\vartheta\cup\nu'$ is noncrossing. By \eqref{other-letters}, $x(j)$ belongs to the space
\[
 \mathcal Y=\cW'(B)\otimes\ell^2([n_2]^{B^c})\otimes\cdots\otimes\ell^2([n_b]^{B^c})
\]
for all $j'$. Since $n_1-1\geq4$, the functions $\one^{(n_1-1)}_{\nu'}$, $\nu'\in NC(B^c)$, are linearly independent. Hence $y_{\nu'}\in\mathcal Y$ for all $\nu'$. Take $\nu'$ to be the restriction of $\nu$ to $B^c$. Then $y_{\nu'}$ is the sum of $x_\nu$, which corresponds to the partition $\vartheta$ of $B$ with one block, and of the vectors $x_{\vartheta\cup\nu'}$ for the other $\vartheta$. The partitions $\vartheta\cup\nu'$ in this sum are proper refinements of $\nu$, and $\vartheta$ is a noncrossing partition of $B$. By \eqref{claim-nu} for these refinements and by \eqref{combine}, the vectors $x_{\vartheta\cup\nu'}$ belong to $\mathcal Y$. Hence $x_\nu\in\mathcal Y$. Since this holds for every block $B$ of $\nu$, we obtain \eqref{claim-nu}.
\end{proof}

\subsection*{Proof of Theorem~\ref{fc}}
Let $N\subset M$ be the inclusion associated with the sequence \eqref{chain-sequence}, where the rotation parameters are chosen as above. By Lemmas~\ref{chain-commutant} and~\ref{nested-lemma}, $N'\cap M=\C$, since there is only one partition of one point. Hence the algebras $P_h$ are factors. By \eqref{chain-index} they form a chain of hyperfinite $\mathrm{II}_1$ factors with $[P_h:P_{h-1}]=n_h$, and \eqref{chain-angle} holds. As in the proof of Proposition~\ref{planar}, the algebras $M_k$ form the Jones tower of $N\subset M$.

It remains to determine the standard invariant. By Lemmas~\ref{chain-commutant} and~\ref{nested-lemma}, the dimension of $N'\cap M_{k-1}$ is the number of chains $\nu_b\leq\cdots\leq\nu_1$ of noncrossing partitions of $k$ points, which is the Fuss--Catalan number
\[
 \frac1{bk+1}\binom{(b+1)k}{k}
\]
by \cite{Kr}. This is the dimension of the Fuss--Catalan algebra with parameters $\sqrt{n_1},\ldots,\sqrt{n_b}$ \cite{BJ}, \cite[Theorem~5]{La}. The Jones projections of $N\subset M$ and of the intermediate subfactors $P_i$ generate a subalgebra of $N'\cap M_{k-1}$ which is the image of this Fuss--Catalan algebra under a homomorphism \cite[Theorem~13]{La}, and this homomorphism is injective because $\sqrt{n_i}\geq2$ for all $i$ \cite[Theorem~14]{La}. Hence $N'\cap M_{k-1}$ is equal to this subalgebra. As in the proof of Proposition~\ref{planar}, $M'\cap M_k$ has the same dimension as $N'\cap M_{k-1}$. It contains the Fuss--Catalan algebra associated in the same way with the chain
\[
 M\subset\langle M,e_{P_{b-1}}\rangle\subset\cdots
 \subset\langle M,e_{P_1}\rangle\subset M_1 ,
\]
whose indices are $n_b,\ldots,n_1$, and which has the same dimension. Thus $N\subset M$ has Fuss--Catalan standard invariant with parameters $\sqrt{n_1},\ldots,\sqrt{n_b}$. The inclusions obtained for different values of $\beta$ are not stably isomorphic, by \eqref{chain-angle} and Proposition~\ref{stable}. \qed

\section{A continuum of subfactors at every real index at least 20}\label{realindices}

We now extend Theorem~\ref{main} and Corollary~\ref{split} to real indices $\lambda\geq20$. As in
the case of integer index, we will recover the parameter of the construction from the smallest
central sequence angle.

\begin{theorem}\label{real-theorem}
For every real number $\lambda\geq20$ there is a constant $b_\lambda>0$ such that for each
$0<\beta<b_\lambda$ there is an irreducible inclusion $N\subset M$ of hyperfinite $\mathrm{II}_1$
factors of index $\lambda$ with standard invariant $\TL(\sqrt\lambda)$ satisfying
\[
 \begin{aligned}
 (M\bt Q)'\cap(N\bt Q)^\omega&=1\otimes Q_\omega,\\
 \sin^2\theta_\omega(N\bt Q\subset M\bt Q)&=\beta
 \end{aligned}
\]
for every free ultrafilter $\omega$, where $Q=\C$ or $Q$ is any $\mathrm{II}_1$ factor. In
particular, the inclusions obtained for different values of $\beta$ are pairwise stably
nonisomorphic, and remain so after tensoring by $Q$.
\end{theorem}

Thus for each such $\lambda$ we obtain two continua of subfactors of $R$ with principal graph
$A_\infty$, by taking $Q=\C$ and $Q=R$. In the first family the relative central sequence algebra is
trivial, and in the second it is isomorphic to $R_\omega$.

We start with the construction of Wan and Wu \cite{WW} at index $d=\lambda-4\geq16$. We add four
leaves at each row of their graph, increasing the index by four. Between successive steps of their
construction we insert pairs of commuting squares as in Sections~\ref{last}--\ref{tower-section}.
Each pair acts on five leaves at each row, the four added leaves and one of the original ones. We
use each original leaf in turn.

These pairs serve two purposes. First, a vector in a higher relative commutant will be determined by
its component on the four added leaves at a single row. The number four enters here
because the noncrossing partition functions of Section~\ref{chains} are linearly independent on four
letters. Second, the dihedral magic unitary of each pair gives a central sequence in $N$. Only four
leaves are moved by this unitary, each of conditional weight $1/\lambda$. Thus the computation of
Section~\ref{last} suggests the value
\begin{equation}\label{real-angle}
 \beta=\frac{4}{\lambda}\sin^2(\varphi/2)=\frac{2(1-\cos\varphi)}{\lambda}.
\end{equation}
To prove the matching lower bound we will estimate the contribution of each martingale difference
separately. The point is to keep the constant in \eqref{real-angle} when passing through squares
which commute only approximately.

\subsection*{The finite dimensional inclusions}
Let $G_0$ be the incidence matrix of a connected component of the graph in \cite[Lemma~3.2]{WW} for
$d\geq16$. Its rows are arranged in levels, with finitely many rows at each level. We regard a
column $i$ as the set of incident rows, distinguishing columns with the same support. A column
meeting just one row is a \emph{leaf}. The other columns, called \emph{bridges}, join rows of two
consecutive levels. Denote by $\mathcal L_a$ the set of original leaves at row $a$, and put
$\ell_a=|\mathcal L_a|$. By \cite[(7)]{WW} there is a vector $h$, constant on each level, such that
\[
 G_0G_0^t h=dh,\qquad h_a>0,\qquad \sum_a h_a^2=1,\qquad
 \lfloor d\rfloor-6\leq\ell_a\leq\lfloor d\rfloor,\qquad 2\ell_a>d .
\]
Denote the four added leaves at each row by $1,2,3,4$ and call them the \emph{marked leaves}. The
resulting incidence matrix $G$ satisfies $GG^t=G_0G_0^t+4I$, so $GG^th=\lambda h$. Put
\[
 w_i=\sum_{a\in i}h_a,\qquad \pi_{ai}=\frac{w_i}{\lambda h_a}\quad(a\in i).
\]
Then $\sum_{i\ni a}\pi_{ai}=1$ and $\pi_{ai}=1/\lambda$ for each leaf at $a$.

At stage $j$ we have the inclusion
\begin{equation}\label{real-inclusion}
 A=\mathcal A_j=\bigoplus_a\End E_a\ \subset\
 B=\mathcal B_j=\bigoplus_i\End F_i,\qquad
 F_i=\bigoplus_{a\in i}E_a,
\end{equation}
given by the diagonal embedding in each column. Only finitely many $E_a$ are nonzero. We call these
rows and the columns meeting them active. We start with $E_o=\C$ at a row $o$ of level zero and all
other spaces zero. Write $\varsigma=\sum_a h_a\dim E_a$. The traces of minimal projections in the
respective summands of $A$ and $B$ are $h_a/\varsigma$ and $w_i/(\lambda\varsigma)$. In particular
\begin{equation}\label{real-expect}
 E_A(x)_a=\sum_{i\ni a}\pi_{ai}x^i_{aa},\qquad
 x\leq\lambda E_A(x)\quad(x\in B,\ x\geq0),
\end{equation}
where $x^i_{aa}$ is the $E_a$-corner of $x^i\in\End F_i$. The inequality holds at every matrix
level. Indeed, applying weighted Cauchy--Schwarz to a square root of $x^i$ gives
$x^i\leq\bigoplus_{a\in i}(w_i/h_a)x^i_{aa}$, also when some $E_a$ vanish.

In describing a step we abbreviate $\mathcal A_{j+1},\mathcal B_{j+1}$ to $A^+,B^+$ and write
$E_b^+,\varsigma^+$ for the new row spaces and normalizing constant. The embedding $A\subset A^+$ is
given by
\[
 E_b^+=\bigoplus_a E_a\otimes H_{ab},\qquad
 X_{ab}=\dim H_{ab},\qquad \Lambda=\varsigma^+/\varsigma,\qquad Xh=\Lambda h.
\]
The last equality expresses preservation of the trace. We describe two ways of embedding $B$ into
$B^+$ which extend this embedding of $A$. All steps are numbered consecutively. We set
$\varepsilon_j=2^{-4j-8}$. Constants in $\lesssim$ may depend on the weighted graph and are
independent of the stage and of $\varphi$.

\subsection*{The graph steps of Wan and Wu}
At a graph step let $\mathcal F_j$ consist of the rows on a finite number of initial levels,
including all endpoints of active columns. Take the sets $\mathcal F_j$ increasing and exhausting
the rows. We call their elements the retained rows at that step. Write $e_{j,a}$ for the unit of row
$a$ in $\mathcal A_j$ and put $p_j=\sum_{b\in\mathcal F_j} e_{j+1,b}$. For each active $a$ and
retained $b$ we require
\begin{equation}\label{real-estimates}
 \left|\frac{X_{ab}}{\Lambda h_a h_b}-1\right|\leq\varepsilon_j,\qquad
 \tr(1-p_j)\leq\varepsilon_j^2 .
\end{equation}
On $B$ we require in addition that
\begin{equation}\label{real-cp}
 (1-\varepsilon_j)p_j E_A(\,\cdot\,)p_j
 \ \leq_{\rm cp}\ p_j E_{A^+}(\,\cdot\,)p_j
 \ \leq_{\rm cp}\ (1+\varepsilon_j)p_j E_A(\,\cdot\,)p_j ,
\end{equation}

where the order is that of completely positive maps. We first recall how these estimates follow on
the original columns from \cite[\S7.1]{WW}. Denote the row multiplicity spaces of one copy of their
embedding by $H^0_{ab}$ and their dimensions by $X^0_{ab}$. We shall take two copies, so that
$H_{ab}=H^0_{ab}\oplus H^0_{ab}$ and both $X^0$ and the corresponding trace ratio are doubled. The
estimates in \eqref{real-estimates} are unchanged by this operation.

First take sufficiently many initial levels, then take a sufficiently large power in
\cite[(11)]{WW}, as in the proof of their Theorem~1.1. The averaging in \cite[(11)--(12)]{WW}
applies on the component since any level preserving graph automorphism taking one vertex of the
component to another preserves the component. This gives \eqref{real-estimates}. For
\eqref{real-cp}, the two expectations at a retained row $b$ are obtained in \cite[(48)]{WW} by the
same compression of
\[
 \bigoplus_i x^i\otimes 1\qquad\text{and}\qquad
 \bigoplus_i x^i\otimes V^{bi}(V^{bi})^* ,
\]
respectively, where $V^{bi}$ is the matrix of \cite[(17)]{WW}. By \cite[Lemma~7.1]{WW} we may
arrange $\|V^{bi}(V^{bi})^*-1\|\leq\varepsilon_j$ for every active $i$ and retained $b$. Comparison
before compression gives \eqref{real-cp} at every matrix level. In passing from $d$ to $\lambda$
both maps on the original columns acquire the same factor $d/\lambda$.

We record two properties of this embedding. Write $K_{il}$ for the multiplicity space from the old
column $i$ to the new column $l$ in one copy, so that in this output the old column algebra acts on
$\bigoplus_i F_i\otimes K_{il}$.
\begin{enumerate}
\item For active $a$, retained $b$, $c\in\mathcal L_a$ and $l\in\mathcal L_b$ we have
\begin{equation}\label{real-rank}
 \dim K_{cl}\gtrsim X^0_{ab}.
\end{equation}
Indeed, by \cite[(12), (15)]{WW} the ratio tends, as the power increases, to
$(\ell_a+\ell_b-d)/(\ell_a\ell_b)$, bounded away from zero since $2\ell_a>d$ and the $\ell_a$ take
only finitely many values.
\item A new bridge $D$ meeting $\mathcal F_j$ receives only original leaves from the active columns.
For fixed active $a$ set $X^0_{aD}=\sum_{b\in D}X^0_{ab}$. By \cite[Lemma~3.4 and (18)]{WW} the
unitary on multiplicities
\[
 U\colon\bigoplus_{c\in\mathcal L_a}K_{cD}\longrightarrow\bigoplus_{b\in D}H^0_{ab}
\]
satisfies
\begin{equation}\label{real-bridge}
 U_{bc}^*U_{bc}=\frac{X^0_{ab}}{X^0_{aD}}1,\qquad
 \dim K_{cD}=\frac{X^0_{aD}}{\ell_a}.
\end{equation}
\end{enumerate}

\subsection*{The four marked leaves}
We use the representations $\pi_p$ on $V_p$ of Section~\ref{exp}. The two generators $s,t$ act there
by unitaries of orders two and three. To realize both with four marked leaves, we use three leaves
for $t$ and observe that the two spectral projections of $\pi_p(s)$ can be read off from the images
of a single input leaf in two different outputs.

Label the copies of the original embedding by $+$ and $-$. Choose a different prime $p=p_{ab}$ for
each pair consisting of an active row $a$ and a retained row $b$, subject to
\begin{equation}\label{real-primes}
 (1-\varepsilon_j)X_{ab}\leq p\leq X_{ab},\qquad p-1\geq4\dim_\C A .
\end{equation}
This is possible by a common amplification and the prime number theorem, since there are only
finitely many pairs at this step. Place $V_p$ in $H_{ab}$ with the two eigenspaces of $\pi_p(s)$ in
the corresponding copies of $H^0_{ab}$. Indeed $|\Tr\pi_p(s)|\leq1$ by \eqref{characters}, and $p$
is odd whereas $X_{ab}$ is even.

For marked leaves $1,2,3$ at $b$ the output in leaf $l$ is
\begin{equation}\label{real-extra}
 \bigoplus_a\sum_{c=1}^3 x_{a,c}\otimes U(u_{ab})_{lc},
\end{equation}
where $x_{a,c}$ denotes the input on leaf $c$ at $a$ and $U$ is as in \eqref{cyclic}. Here $u_{ab}$
acts by $\pi_p(t)$ on $V_p$ and by the identity on its orthogonal complement. For omitted $b$ take
$u_{ab}=1$. The row relations give a unital $*$-homomorphism and the column relations show that the
sum over the three outputs is the usual amplification of the sum over the inputs.

Choose one original output leaf $l_b$ at each $b$. Write $\phi_b$ for its representation of the old
column algebra in one copy of the original embedding, and put
\[
 r_b(x)=\bigoplus_a x_{a,4}\otimes1_{H^0_{ab}} .
\]
Interchange the outputs $4$ and $l_b$ in the minus copy. Thus the representations in these two
leaves of $B^+$ are
\begin{equation}\label{real-exchange}
 \Phi_{b,4}(x)=
 \begin{pmatrix}r_b(x)&0\\0&\phi_b(x)\end{pmatrix},
 \qquad
 \Phi_{b,l_b}(x)=
 \begin{pmatrix}\phi_b(x)&0\\0&r_b(x)\end{pmatrix}.
\end{equation}
All other original outputs are simply doubled. In particular the bridges are unchanged in each copy.
The sum of the old leaf-$4$ units acts in \eqref{real-exchange} as the projections onto the plus and
minus copies, respectively. On $V_p$ these are precisely the two spectral projections of $\pi_p(s)$.

The two representations $r_b,\phi_b$ agree on $A$, and both leaves have the same weight. Thus the
exchange preserves the row embedding, the trace and the sum of the two contributions to $E_{A^+}$.
Before the exchange the original columns carry their original traces multiplied by $d/\lambda$, and
trace preservation on the marked leaves follows from $Xh=\Lambda h$ and the column relations in
\eqref{real-extra}. The two expectations agree on the marked inputs before the exchange. This proves
\eqref{real-cp} for the full embedding.

\subsection*{The magic unitary commuting squares.}
Between successive graph steps, which give only approximate commuting squares, we insert pairs of genuine commuting squares as follows.
At each row list the original leaves, repeating the last to make the lengths equal. Call the current
leaf $5$. At each list position use on $1,2,3,4,5$ the pair
\begin{equation}\label{real-pair}
 \begin{aligned}
 W=\Umod_p&=U(\pi_p(s))_{\{1,2\}}\oplus U(\pi_p(t))_{\{3,4,5\}},\\
 U_\varphi=\Udih_\varphi&=U(v_+)_{\{1,3\}}\oplus U(v_-)_{\{4,5\}}\oplus I_{\{2\}},
 \end{aligned}
\end{equation}
with $v_\pm$ as in \eqref{rotations}. Amplify all rows first by $V_p$ and then by $\C^2$. On the
selected leaves use $x\mapsto(\sum_c x_c\otimes U_{lc})_l$ for the indicated magic unitary, and
amplify all other columns identically. Both squares commute exactly by equality of the leaf weights.
Put $p_j=1$ at such steps.

Insert one full list of pairs between consecutive graph steps. Its length is bounded in terms of
$d$. Use the same pair at all rows, with a fresh prime $p$ satisfying $p-1\geq4\dim_\C A$ at the
start of the pair. Keep $0<\varphi<\pi/2$ fixed.

\subsection*{The limit}
Let $N,M$ be the tracial closures of $\bigcup_j\mathcal A_j,\bigcup_j\mathcal B_j$. At a graph step,
computing the trace of $e_{j,a}e_{j+1,b}$ gives by \eqref{real-estimates}
\begin{equation}\label{real-row}
 E_{\mathcal A_j}(e_{j+1,b})
 =\sum_{a\ {\rm active}}\frac{h_b X_{ab}}{\Lambda h_a}e_{j,a}
 =h_b^2 1+O(\varepsilon_j h_b^2)\qquad(b\in\mathcal F_j)
\end{equation}
in operator norm. At an exact step $e_{j+1,a}=e_{j,a}$. It follows that $\tr(e_{j,a})\to h_a^2$ for
every fixed $a$.

To see that $N$ is a factor, let $z\in Z(N)$. Then $E_{\mathcal A_j}(z)$ is a scalar $f_j(a)$ on
each active row $a$. Each $f_j(a)$ is an average of the $f_{j+1}(b)$, and at every sufficiently late
graph step the coefficient of $f_{j+1}(o)$ is at least $h_o^2/2$ for all $a$. Subtracting this
common contribution shows that the diameter of the values of $f_j$ is at most $1-h_o^2/2$ times that
of $f_{j+1}$. At exact steps the diameters are equal. Since they are bounded by $2\|z\|$, every
$f_j$ is constant. Thus $N$ is a factor, infinite dimensional by construction, so $N\cong R$.

For any finite von Neumann algebra $Q$ with a faithful normal tracial state, tensoring the
expectations by the identity of $Q$, we have
\begin{equation}\label{real-approx}
 \|E_N x-E_{\mathcal A_j}x\|_2\lesssim\varepsilon_j\|x\|,
 \qquad x\in\mathcal B_j\bt Q .
\end{equation}
Indeed, on a positive contraction the one step difference $E_{\mathcal A_{j+1}}-E_{\mathcal A_j}$
has norm at most $\varepsilon_j$ on $p_j$ by \eqref{real-cp}. On the remaining rows its $2$-norm is
at most $2\sqrt{\tr(1-p_j)}$. Apply linearity and sum over the later steps, using that exact steps
contribute zero. This proves \eqref{real-approx} uniformly in $Q$.

\subsection*{The higher relative commutants}
We will recover a central vector from its component on the four marked leaves at $o$. Since the squares
commute only approximately, we first compare the relative tensor products.

For $k=1$ put $\mathcal V_1=N'\cap M$. After proving irreducibility and computing the index, we take
for $k\geq2$ the space $\mathcal V_k$ of $N$-central vectors in $L^2(M)^{\otimes_N k}$. It
identifies with $N'\cap M_{k-1}$ by iterating the usual isometries
\[
 L^2(M_{r-1})\otimes_N L^2(M)\longrightarrow L^2(M_r),\qquad
 x\otimes y\longmapsto\lambda^{r/2}x e_r\cdots e_1 y .
\]
The Jones relations give the isometry, and $M_r$ is spanned by $M_{r-1}e_r\cdots e_1M$. By averaging
over $\mathcal U(N)$, the central vectors in $L^2(M_{k-1})$ lie in $L^2(N'\cap M_{k-1})=N'\cap
M_{k-1}$. Thus every vector in $\mathcal V_k$ is a finite sum of elementary tensors with entries in
$M$.

Fix a finite dimensional subspace $\mathcal V\subset\mathcal V_k$. Choose such expressions on a
basis and extend them linearly to $\mathcal V$. For $\xi\in\mathcal V$ replace each entry by its
expectation onto $\mathcal B_j$ and average the resulting tensor under $\eta\mapsto u\eta u^*$,
$u\in\mathcal U(\mathcal A_j)$. Denote the resulting $\mathcal A_j$-central tensor in $L^2(\mathcal
B_j)^{\otimes_{\mathcal A_j}k}$ by $\xi_j$. Let $\iota$ denote the map to the next relative tensor
product given by embedding the entries. We claim that
\begin{equation}\label{real-comparison}
 \|\xi_j\|\longrightarrow\|\xi\|,\qquad
 \|\iota\xi_j-\xi_{j+1}\|\longrightarrow0 .
\end{equation}

For elementary tensors $u=(x_i)_{i=1}^k$, $v=(y_i)_{i=1}^k$ with uniformly bounded entries in $B$,
their inner product is $\tr(D_1)$, where
\[
 D_{k+1}=1,\qquad D_i=E_A(x_iD_{i+1}y_i^*)\quad(i=k,\ldots,1).
\]
Replacing $E_A$ throughout by $E_{A^+}$ or by $E_N$ changes $D_1$ by $O(\varepsilon_j)$ in $L^2$. At
each stage of the recursion we apply the one step estimate or \eqref{real-approx} to the old element
$x_iD_{i+1}y_i^*\in B$ and use boundedness of the entries for the error from the preceding stage. In
particular, for any contraction $b\in A^+$,
\begin{equation}\label{real-pairing}
 \langle b\,\iota u,\iota v\rangle
 =\langle E_A(b)u,v\rangle+O(\varepsilon_j),
\end{equation}
since $b$ stays outside the recursion under the trace.

By sesquilinearity these comparisons hold on convex hulls of sums with a bounded number of terms and
uniformly bounded entries. This includes the averages defining $\xi_j$, also after multiplication in
each position by a central column projection. In the limiting tensor product the tensors of the
approximating entries converge to $\xi$ by $L^2$-continuity on bounded sets. Averaging preserves
this convergence since $\xi$ is $N$-central. Comparing norms with the limit, first for $\xi_j$ and
then at stage $j+1$ for $\iota\xi_j-\xi_{j+1}$, proves \eqref{real-comparison}. This argument
requires no uniform bound on $\iota$ on arbitrary tensors.
Since the expressions were chosen on a fixed basis, the estimates are uniform on the
unit sphere of $\mathcal V$. Thus we may let $\xi$ vary with $j$.

For a set $I$ of columns let $P_I$ be the orthogonal projection obtained by multiplying
each tensor entry by the sum of their units. Write $\mathcal L=\bigcup_a\mathcal L_a$.

\begin{lemma}\label{real-slices}
Let $I$ consist of the four marked leaves at each row and any collection of bridges.
At either end $j$ of a full list of pairs \eqref{real-pair}, uniformly for unit vectors
$\xi\in\mathcal V$, we have as $j\to\infty$
\begin{equation}\label{real-restriction}
 \|P_{I\cup\mathcal L}\xi_j\|\leq C_k\|P_I\xi_j\|+o(1).
\end{equation}
The same estimate holds with $e_{j,o}\xi_j$ in place of $\xi_j$.
\end{lemma}

\begin{proof}
Consider one pair. The five selected leaves give five copies of the unit $A$-bimodule.
Indeed, let $z_i$ be the sum of the units of leaf $i$ over the active rows.
Then $E_A(z_i)=1/\lambda$, giving
\[
 L^2(B)=Y\oplus\big(L^2(A)\otimes\C^5\big),\qquad
 a\otimes\delta_i\longmapsto\sqrt\lambda\,z_i a ,
\]
where $Y$ consists of the other columns. Thus the summand of the relative tensor product
with selected leaves in precisely the positions $J\subset\{1,\ldots,k\}$ is
\[
 Y^{\otimes_A(k-r)}\otimes(\C^5)^{\otimes r},
 \qquad r=|J|,\qquad Y^{\otimes_A0}=L^2(A).
\]

At an exact step the inclusion is amplified by a matrix factor $F$. Multiplying the
$F$-entries in order identifies the new relative tensor product with the old one tensored
with $L^2(F)$. This identifies the central spaces by $\eta\mapsto\eta\otimes1_F$,
independently of the selected leaves. On our summand the embedding of entries is
$1\otimes\iota_U$ of \eqref{words}, since $U$ is the same at every row and positions
outside $J$ contribute $1_F$.

Let $u,w$ be the components of the central approximants before and after the pair in
this identification. The isometries preserve $J$. Applying their adjoints in
\eqref{real-comparison} and using \eqref{transfer} and \eqref{Pi} gives, for $r>0$,
\[
 u=\cS_W\cS_{U_\varphi}w+o(1)=\Pi\cS_{U_\varphi}w+o(1),\qquad
 \|u\|=\|w\|+o(1),
\]
with the transfers acting only on the letters. By Lemma~\ref{common} for $n=5$ and
finite dimensionality, $\Pi\cS_{U_\varphi}$ is the identity on the $S_5^+$-invariants
and a strict contraction on their orthogonal complement. The same bound holds after
tensoring with the identity on the first factor. Since the norm loss is $o(1)$,
$w$ is within $o(1)$ of the invariants in the letter variables, and $u=w+o(1)$.
The latter is immediate for $r=0$. Summing over $J$ and using the bounded length of the
list, we may use the same central tensor throughout, up to $o(1)$.

On the invariant space, restriction to the four marks is bounded below. Indeed, the
spanning functions $\one_\nu^{(5)}$, $\nu\in NC(J)$, of Section~\ref{chains} restrict
to the linearly independent functions $\one_\nu^{(4)}$ \cite[Theorem~3.2]{BCF}.

Starting with $I$, adjoin the original leaves in list order. Let $K'$ be obtained from
the current set $K$ by adding leaf $5$ at each row. In the $J$-summand of $P_{K'}\xi_j$,
positions outside $J$ use only columns of $K$. This condition acts on the first factor
alone, as does fixing the initial row at $o$. Restricting the letters in $J$ to the marks
therefore controls the norm of this summand up to $o(1)$ and gives a component of
$P_K\xi_j$. Summing the squared bounds over $J$ and iterating gives \eqref{real-restriction}.
\end{proof}

\begin{proposition}\label{real-TL}
The inclusion $N\subset M$ is irreducible, has index $\lambda$ and has standard invariant $\TL(\sqrt\lambda)$.
\end{proposition}

\begin{proof}
At a graph step $j\to j+1$ put $e=e_{j+1,o}$. The component of $e\xi_{j+1}$ on
the marked leaves lies in $(\C^4)^{\otimes k}$, since the central part of $L^2(A^+)$ at
$o$ is spanned by $e/\|e\|_2$. Apply the proof of Lemma~\ref{real-slices} to the
first pair after the step with $J=\{1,\ldots,k\}$. This component is then within $o(1)$
of the span of $\one_\nu^{(4)}$, $\nu\in NC(J)$.

If $\dim\mathcal V>\frac1{k+1}\binom{2k}{k}$, linearity allows us to choose at each graph step a
unit vector $\xi\in\mathcal V$ whose marked component is orthogonal to this span, hence $o(1)$.
By \eqref{real-restriction} at $o$ with no bridges, the entire component on leaves at
$o$ is then $o(1)$.

Before the step let $I$ consist of all marks and bridges, and put $\zeta_j=P_I\xi_j$
for the same $\xi$. No bridge meeting $o$ receives an old mark or bridge, by the
property preceding \eqref{real-bridge}. Thus $e\,\iota(\zeta_j)$ uses only leaves at
$o$ in the first position. Its right support there is at most $e$, so balancing over
$A^+$ passes $e$ to the next position, and the argument repeats. The resulting vector
is bounded by \eqref{real-pairing} with $u=v=\zeta_j$. Hence
\[
 o(1)=\langle e\,\iota(\zeta_j),\xi_{j+1}\rangle
 =\langle E_A(e)\zeta_j,\xi_j\rangle+o(1)=h_o^2\|\zeta_j\|^2+o(1)
\]
by \eqref{real-comparison}, \eqref{real-pairing} and \eqref{real-row}.
Applying \eqref{real-restriction} before the step with all bridges gives
$\|\xi_j\|=o(1)$, contradicting \eqref{real-comparison}.

As $\mathcal V$ was arbitrary, for $k=1$ this gives $N'\cap M=\C$, so $M$ is a factor. Applying
\eqref{real-expect} to $E_{\mathcal B_j}(x)$ and passing to the limit gives
$E_N(x)\geq\lambda^{-1}x$ for $x\in M^+$. Conversely the sum $q_j$ of one leaf unit at each active
row has trace $1/\lambda$ and $\|E_N(q_j)-\lambda^{-1}1\|_2\to0$ by \eqref{real-approx}. If
$E_N(x)\geq c x$ for $x\in M^+$, then $c\,\tr(q_j)\leq\tr(E_N(q_j)q_j)$, so $c\leq1/\lambda$. Thus
$[M:N]=\lambda$ by \cite[Theorem~2.2]{PP}.

We may now apply the argument for every $k$. The algebra generated by $1,e_1,\ldots,e_{k-1}$ attains
the dimension bound in $N'\cap M_{k-1}$. As in the proof of Proposition~\ref{planar}, this gives the
assertion about the standard invariant.
\end{proof}

\subsection*{The angle}
At each dihedral step let $x$ be the element of $A^+$ given by $1\otimes Z$ at every row, with $Z$
as in Section~\ref{last}. It commutes with $A$. If $z_i$ are the units of the old columns, put
$y=\sum_i z_i x z_i$. On the leaves moved by $v_\pm$ this replaces $Z$ by its compression to the two
diagonal blocks of $v_\pm$, namely
\[
 \tfrac12(Z+v_\pm Zv_\pm)=\cos(\varphi/2)v_\pm .
\]
Elsewhere $y=x$. Thus $y$ commutes with $B$, since in each output the old matrices act on the first
factor and the compressed matrix commutes with the spectral projections on the second. The squared
distance on each of the four moved leaves is $\sin^2(\varphi/2)$ in normalized trace. Consequently
\begin{equation}\label{real-witness}
 \tr(x)=0,\qquad \|x\|_2=1,\qquad \|x-y\|_2^2=\frac4\lambda\sin^2(\varphi/2)=\beta .
\end{equation}
Enumerating the dihedral steps in increasing order gives central sequences in $N$ and $M$,
respectively. To show that they realize the smallest angle we must prove a lower bound for
\emph{all} central sequences, and determine the intersection of the two central sequence algebras.

\subsection*{An estimate for martingale differences}
We compare each martingale difference to the commutant of an earlier algebra. Let $B\otimes\overline
B$ act on $L^2(M)$ by $(a\otimes\bar b)x=axb^*$, and on the first factor of $L^2(M\bt Q)$ in the
same way. For a positive contraction $S\in B\otimes\overline B$ put
\[
 \mathcal E_S(x)=\langle(1-S)x,x\rangle .
\]
For $S$ the average of $u\otimes\bar u$ over $\mathcal U(B)$ this is the squared distance to the
vectors commuting with $B$. We shall use a small modification of this average.

At stage $j$ call a positive contraction $S\in B\otimes\overline B$ admissible if
\begin{equation}\label{real-marginals}
 (\id\otimes\overline{E_A})(S)\leq\lambda^{-1}1,\qquad
 (E_A\otimes\id)(S)\leq\lambda^{-1}1 .
\end{equation}
These bounds will control the row and column sums of a matrix of operators on the five leaves.

Start at a stage $m$ immediately before a graph step, with an admissible $S_m$. Regard $S_j$ as an
element of $B^+\otimes\overline{B^+}$ at the next step. At exact steps set $S_{j+1}=S_j$, and at
graph steps put
\begin{equation}\label{real-update}
 q=p_j\otimes\overline{p_j},\qquad S_{j+1}=(1+\varepsilon_j)^{-1}q S_j q .
\end{equation}
Admissibility is preserved. Indeed, by bimodularity and \eqref{real-cp},
\[
 (\id\otimes\overline{E_{A^+}})(S_{j+1})
 \leq q(\id\otimes\overline{E_A})(S_j)q\leq\lambda^{-1}1 ,
\]
and similarly for the other bound. Since $qv=p_jvp_j$ and $\tr(1-p_j)\leq\varepsilon_j^2$,
\begin{equation}\label{real-change}
 |\mathcal E_{S_{j+1}}(v)-\mathcal E_{S_j}(v)|\lesssim\varepsilon_j
 \qquad(\|v\|\leq2).
\end{equation}

\begin{lemma}\label{real-increment}
Suppose that for the sequence just defined and some $\beta>0$, at each $j\geq m$ we have
\begin{equation}\label{real-bound}
 \mathcal E_{S_j}(w)\geq\beta\|w\|_2^2-C\varepsilon_j\|w\|^2
 \quad\text{for }w\in A^+\bt Q,\quad E_{A\bt Q}(w)=0 .
\end{equation}
Then for every contraction $x\in N\bt Q$,
\begin{equation}\label{real-tail}
 \beta\|x-E_{\mathcal A_m\bt Q}(x)\|_2^2
 \leq\mathcal E_{S_m}(x)+O(\varepsilon_m).
\end{equation}
The error is uniform in $m,Q$ if the constant in \eqref{real-bound} is uniform.
\end{lemma}

\begin{proof}
Put $u_j=E_{\mathcal A_j\bt Q}(x)$ and $d_j=u_{j+1}-u_j$. We claim that
$\|E_B(d_j)\|_2\lesssim\varepsilon_j$, where we suppress tensoring by $\id_Q$.
At exact steps $E_B(d_j)=0$ by the commuting square property.

At a graph step put $p=p_j$. Pairing \eqref{real-cp} on positive elements of $B\bt Q$
with a positive contraction $w\in A^+\bt Q$ gives, by trace duality,
\[
 (1-\varepsilon_j)E_A(pwp)\leq E_B(pwp)\leq(1+\varepsilon_j)E_A(pwp).
\]
Thus $\|(E_B-E_A)(pwp)\|\leq\varepsilon_j$. Since $p$ is central in $A^+$,
$\|w-pwp\|_2\leq\varepsilon_j$ by \eqref{real-estimates}. By linearity this gives
$\|(E_B-E_A)w\|_2\lesssim\varepsilon_j$ for every contraction $w\in A^+\bt Q$.
Taking $w=u_{j+1}$ proves the claim, since $E_A(u_{j+1})=u_j$.

Now $S_ju_j\in B\bt Q$ has $2$-norm at most one, so the cross term satisfies
$|\langle S_ju_j,d_j\rangle|\leq\|E_B(d_j)\|_2\lesssim\varepsilon_j$.
Expanding the energy of $u_j+d_j$ and using \eqref{real-change} and \eqref{real-bound} gives
\[
 \mathcal E_{S_{j+1}}(u_{j+1})-\mathcal E_{S_j}(u_j)
 =\mathcal E_{S_j}(d_j)+O(\varepsilon_j)
 \geq\beta\|d_j\|_2^2-O(\varepsilon_j).
\]
Sum from $m$ to $k-1$ and drop the nonnegative initial energy. Applying \eqref{real-change}
to $u_k$ at each step replaces $S_k$ by $S_m$ at cost $O(\sum_{j\geq m}\varepsilon_j)
=O(\varepsilon_m)$. Let $k\to\infty$ and use orthogonality of the differences.
\end{proof}

\subsection*{The initial average and the ultrapower}
At stage $m$ write $n_a=\dim E_a$, $d_i=\dim F_i$ and let $z_i$ be the unit of the $i$th column.
Choose matrix units adapted to $F_i=\bigoplus_{a\in i}E_a$. For the active columns put
\begin{equation}\label{real-initial}
 P_i=\frac1{d_i}\sum_{u,v=1}^{d_i}e^i_{uv}\otimes\overline{e^i_{uv}},
 \qquad
 \alpha_i=\frac{d_i}{w_i\max_{a\in i}(n_a/h_a)},\qquad
 S_m=\sum_i\alpha_i P_i .
\end{equation}
The $P_i$ are mutually orthogonal projections. Their sum acts by averaging conjugation over
$\mathcal U(B)$. Since $d_i=\sum_{a\in i}n_a$, we have $0<\alpha_i\leq1$. On the $(i,a)$ block with
$a\in i$, \eqref{real-expect} gives
\[
 \|(\id\otimes\overline{E_A})(\alpha_i P_i)_{i,a}\|
 =\frac{\alpha_i}{d_i}\frac{w_i}{\lambda h_a}\,n_a\leq\lambda^{-1}.
\]
Indeed the sum of matrix units surviving in this block is the rank one operator associated with the
diagonal vector in $E_a\otimes\overline E_a$, of squared norm $n_a$. Symmetry gives the other
inequality in \eqref{real-marginals}. For each fixed column $i$, \eqref{real-row} gives
$n_a/\varsigma\to h_a$ at every endpoint. Hence $\alpha_i\to1$ and $\tr(z_i)\to w_i^2/\lambda$. The
limiting masses sum to one since $\|G^th\|_2^2=\lambda$. Thus
\begin{equation}\label{real-mean}
 \mathcal E_{S_m}(1)=\sum_i(1-\alpha_i)\tr(z_i)\longrightarrow0 .
\end{equation}

\begin{proposition}\label{real-ultra}
Suppose \eqref{real-bound} holds uniformly for the sequences starting with \eqref{real-initial}
immediately before graph steps and for all finite tracial coefficient algebras. For any sequence of
such algebras $Q_n$ let
\[
 \mathcal D=1\otimes\prod_\omega Q_n,\qquad
 \mathcal X=(N\otimes1)'\cap\prod_\omega(N\bt Q_n),\qquad
 \mathcal Y=(M\otimes1)'\cap\prod_\omega(M\bt Q_n),
\]
where the products are tracial ultraproducts. Then
\begin{equation}\label{real-central}
 \beta\|x-E_{\mathcal D}(x)\|_2^2\leq\|x-y\|_2^2
 \qquad(x\in\mathcal X,\ y\in\mathcal Y).
\end{equation}
\end{proposition}

\begin{proof}
For fixed $m$ the coordinatewise expectation onto $\mathcal A_m\bt Q_n$ induces the expectation onto
$\mathcal A_m\bt\prod_\omega Q_n$, by finite dimensionality. On $\mathcal X$ this is $E_{\mathcal
D}$. Indeed, for $x\in\mathcal X$ and $q\in\mathcal D$ the functional $a\mapsto\tr(xqa)$ on the
factor $N$ is normal and tracial. Thus $\tr(xqa)=\tr(xq)\tr(a)$, which determines the expectation by
taking $a\in\mathcal A_m$.

By the finite sum in \eqref{real-initial}, $P=\sum_i P_i$ still acts on the ultraproduct
by averaging over $\mathcal U(\mathcal B_m)$. It fixes $y\in\mathcal Y$. Since $P_i x=z_iPx$,
\[
 \mathcal E_{S_m}(x)=\|x-Px\|_2^2+\sum_i(1-\alpha_i)\|z_iPx\|_2^2
 \leq\|x-y\|_2^2+\|x\|^2\mathcal E_{S_m}(1).
\]
Apply \eqref{real-tail} to bounded representatives of $x$, rescaling by a common bound.
Pass to the ultralimit, then let $m$ tend to infinity and use \eqref{real-mean}.
\end{proof}

To prove \eqref{real-bound}, any uniform positive constant suffices at graph and modular steps. At
the dihedral steps we need the full value of $\beta$ in \eqref{real-angle}. There we use that $S_j$
has passed unchanged through the preceding modular step on the same five leaves.

\subsection*{The two exact steps}
In applying the estimates of Section~\ref{exp} we work coefficient by coefficient in an
orthonormal basis of $L^2(Q)$ and sum. Thus $Q$ does not enter the dimension bounds.

\begin{lemma}\label{real-exact}
Put $\gamma=\kappa^2/(48\cdot5)$. If $\lambda\beta/5\leq\gamma/10$, then \eqref{real-bound} holds
at both steps of every exact pair, with no error term.
\end{lemma}

\begin{proof}
Let $S$ be the admissible contraction at the beginning of the pair \eqref{real-pair}.
Fix an active row $a$ and denote the units of its selected leaves by $z_1,\ldots,z_5$.
Let $C_{ij}$ be the action of
$(z_i\otimes\bar z_j)S$ on $\HS(E_a)$. These operators are positive. Each selected leaf has
conditional weight $1/\lambda$. Keeping just these leaves in the first inequality of
\eqref{real-marginals} gives $\lambda^{-1}\sum_j C_{ij}\leq\lambda^{-1}I$.
The second gives the column bound, so $C$ satisfies \eqref{matrix-sums}.

Since $S$ is unchanged at both steps, its successive matrices on the selected leaves are
$C^W$ and $(C^W)^{U_\varphi}$ by \eqref{matrix-update}. The five outputs carry the same row
matrix, each with weight $1/\lambda$. Thus their contributions to $\mathcal E_S$, computed
with the row trace, are the quadratic forms of
\[
 \frac5\lambda\,\Delta(C^W)\qquad\text{and}\qquad
 \frac5\lambda\,\Delta\big((C^W)^{U_\varphi}\big),
\]
respectively. The remaining outputs contribute nonnegatively.

At each step the increment has zero partial trace over the new matrix factor.
Since $p-1\geq4\dim_\C A\geq4\dim\HS(E_a)$, Proposition~\ref{both} with $n=5$ gives the gap
$\gamma$ on the modular increment and the twisted gap $\gamma$ on the entire row space after
this step. Lemma~\ref{lastrow} applied to $C^W$ therefore gives the gap
$\delta=2(1-\cos\varphi)/5=\lambda\beta/5$ on the dihedral increment. Since $\gamma\geq\delta$ and
$(5/\lambda)\delta=\beta$, summing over the rows proves the assertion.
\end{proof}

\subsection*{The estimate at a graph step}
We prove that there is a constant $g_\lambda>0$, independent of $\varphi$, such that at each graph step
\begin{equation}\label{real-graph-bound}
 g_\lambda\,\dist_2(x,A\bt Q)^2
 \leq\mathcal E_S(x)+O(\varepsilon_j)\qquad(x\in A^+\bt Q,\ \|x\|\leq1)
\end{equation}
for every admissible $S$. There are two things to prove. First, the modular group will allow us to
replace $x_b$ by a direct sum of matrices $y_{ab}\otimes 1_{H_{ab}}$. We will then use the bridges
to replace $y_{ab}$ by a matrix depending only on $a$.

In both arguments we follow one input leaf at each row, treating all complementary inputs together.
Choose a partition of $1$ by central projections $z_0,\ldots,z_{q-1}$ in $B$ with $z_0$ the sum of
one leaf unit at each active row. Identify $z_0B$ with $A$ by $z_0a\leftrightarrow a$. Put
\[
 S^{(i)}=(z_0\otimes\bar z_i)S\in A\otimes\overline B,\qquad
 D_i=\lambda(\id\otimes\overline{E_A})(S^{(i)})\in A\otimes\overline A .
\]
The matrix inequality in \eqref{real-expect} gives $S^{(i)}\leq D_i$ in $A\otimes\overline B$, and
the first bound of \eqref{real-marginals} gives $\sum_iD_i\leq1$. Increase $D_{q-1}$ to make the sum
equal to $1$.

In an output representation $\pi$ of $B$ write $P_i=\pi(z_i)$. On the range of $P_0$ the
representation of $z_0 A$ agrees with that of $A$, and every $P_i$ commutes with $\pi(A)$.
Consequently for a matrix $L$ in this output the contribution to the energy from left input $z_0$ is
bounded below by
\begin{equation}\label{real-complement}
 \sum_i\|(1-D_i)^{1/2}(P_0 L P_i)\|_2^2 .
\end{equation}
Indeed the blocks $P_0LP_i$ reduce $S$ by centrality, so we may use $S^{(i)}\leq D_i$. The advantage
is that the $D_i$ act through the row algebra. Thus after applying \eqref{real-complement} we may
split into row pairs even if a complementary input mixes them. In each output we use the ordinary
matrix trace tensored with the trace of $Q$ and keep the trace weight of the column outside the sum.

\begin{lemma}\label{real-prime}
For every contraction $x\in A^+\bt Q$ there is a contraction $x^0\in A^+\bt Q$, zero off the
retained rows, with
\begin{equation}\label{real-scalar}
 x_b^0=\bigoplus_a y_{ab}\otimes1_{H_{ab}}\quad(b\in\mathcal F_j),\qquad
 \|x-x^0\|_2^2\lesssim\mathcal E_S(x)+\varepsilon_j ,
\end{equation}
where $y_{ab}\in\End E_a\bt Q$.
\end{lemma}

\begin{proof}
Compress $x$ on both sides to the subspaces $E_a\otimes V_{p_{ab}}$ of the retained rows, and call
the result $x'$. By \eqref{real-estimates} and \eqref{real-primes} the discarded trace is
$O(\varepsilon_j)$, so $\|x-x'\|_2^2=O(\varepsilon_j)$.

For $s$ take $z_0$ to be the sum of the old leaf-$4$ units and $z_1=1-z_0$. By \eqref{real-exchange}
the two images of $z_0$ are the projections onto the two sign spaces. For $t$ take $z_0,z_1$ from
the old leaves $1,2$, and take their complement for $z_2$. In the three outputs in
\eqref{real-extra}, $z_2$ acts just as the old leaf-$3$ units. Thus on the compressed space we have
the same cyclic description for both generators. Number the inputs and outputs from $0$ to $q-1$,
with $q$ the order of $g=s$ or $t$. In output $l$, the projection of input $i$ on $V_p$ is the
spectral projection of $\pi_p(g)$ for $\zeta^{i-l}$, where $\zeta=\exp(2\pi i/q)$, by
\eqref{cyclic}.

Fix $b$ and a pair of old rows $a,a'$. Write $p=p_{ab}$, $p'=p_{a'b}$. A scalar coefficient of the
corresponding block of $x'_b$ belongs to
\[
 \operatorname{Hom}(E_{a'},E_a)\otimes\operatorname{Hom}(V_{p'},V_p).
\]
Denote it by $\eta$, and put $\rho(g)Y=\pi_p(g)Y\pi_{p'}(g)^*$ on the second space. On the first
space use the $(a,a')$ blocks of the $D_i$, still denoted by $D_i$. For fixed $i$, summing the
projections $L\mapsto P_0LP_i$ over the $q$ outputs gives the spectral projection $R_{-i}$ of
$\rho(g)$ for $\zeta^{-i}$ on the second space. Indeed, in output $l$ the left and right spectral
labels are $-l$ and $i-l$, respectively. Put $T_g=\sum_i\zeta^iD_i$. This is a contraction, obtained
by compressing the diagonal phases by the isometry with entries $D_i^{1/2}$. Summing
\eqref{real-complement} over these outputs gives on $\eta$ the lower bound
\begin{equation}\label{real-fourier}
 \sum_i\langle((1-D_i)\otimes R_{-i})\eta,\eta\rangle
 \geq\tfrac12\Re\langle(1-T_g\otimes\rho(g))\eta,\eta\rangle .
\end{equation}
On $R_{-i}$ the expression on the right has coefficients $(1-\Re\zeta^{j-i})/2$ on $D_j$, which
vanish for $j=i$ and are at most one.

The invariant space of $\rho$ is zero if $a\ne a'$ by the direct product action, and consists of the
scalar matrices if $a=a'$ by irreducibility. Split off this invariant space, which reduces both
operators on the right of \eqref{real-fourier} and contributes nonnegatively. On its orthogonal
complement the sum of the two right sides is the real part of the quadratic form of
\[
 \tfrac12\big(2I-T_s\otimes\rho(s)-T_t\otimes\rho(t)\big).
\]
Apply Lemma~\ref{rank-lemma} with $m=2$, the contraction $\operatorname{diag}(T_s,T_t)$ and
$\mu=I_2$. The two squared coefficients are one, and \eqref{real-primes} gives
$\min(p,p')-1\geq4\dim_\C A\geq4\dim E_a\dim E_{a'}$. We obtain a lower bound of
$\kappa^2/16$ times the squared norm of this component.

The two generators use disjoint sets of output leaves, each with trace weight
$h_b/(\lambda\varsigma^+)$. Summing over the row pairs, over $b$ and over the coefficients in
$L^2(Q)$ therefore gives
\[
 \frac{\kappa^2}{16\lambda}\|x'-x''\|_2^2\leq\mathcal E_S(x'),
\]
where $x''$ is obtained by retaining just the invariant components. The diagonal blocks of $x''$ are
$y_{ab}\otimes1_{V_p}$ with $y_{ab}$ normalized partial traces, hence contractions. Extending these
blocks to the full $H_{ab}$ costs $O(\varepsilon_j)$ in squared norm. Since $\mathcal
E_S(x')^{1/2}\leq\mathcal E_S(x)^{1/2}+\|x-x'\|_2$, this proves \eqref{real-scalar}.
\end{proof}

\subsection*{The bridges}
For fixed $a$ we now have to estimate the variation of $y_{ab}$ with $b$. The following Poincar\'e
inequality has a constant independent of the number of retained levels.

\begin{lemma}\label{real-poincare}
For every sufficiently large finite set $F$ of initial levels and every function $b\mapsto f_b$ from
$F$ to a Hilbert space,
\begin{equation}\label{real-energy}
 \inf_y\sum_{b\in F}h_b^2\|f_b-y\|^2
 \lesssim\sum_{D\subset F}\ \sum_{\{b,b'\}\subset D}
 h_bh_{b'}\|f_b-f_{b'}\|^2 ,
\end{equation}
where the first sum on the right is over bridges and the second is over unordered pairs of distinct rows.
\end{lemma}

\begin{proof}
For a finite graph this is immediate from connectedness. In the infinite case choose a finite
connected set $F_0$ of initial levels. Such a set exists since the finitely many bottom rows can be
connected by finitely many paths and every row has a path down to the bottom. Write $\mu_i$ for the
sum of $h_b^2$ over level $i$. The choice of links in \cite[Appendix~A]{WW} gives
\begin{equation}\label{real-decay}
 \mu_{i+r}\leq C\vartheta^r\mu_i\qquad(i,r\geq0)
\end{equation}
for some $C>0$ and $0<\vartheta<1$. We explain the uniformity in $i$ below.

On $\ell^2(F,h^2)$ let $P$ average over the predecessors of each row in its incoming bridge, and set
$Pf=0$ on $F_0$. A uniform row on a level has a uniform predecessor on the preceding level by
biregularity. Since $h$ is constant on each level, Jensen's inequality gives
\[
 \|P^r\|^2\leq \sup_i\mu_{i+r}/\mu_i\leq C\vartheta^r .
\]
Thus $(1-P)^{-1}=\sum_{r\geq0}P^r$ is bounded independently of $F$. Subtract the $h^2$-weighted mean
of $f$ on $F_0$ and denote the resulting function by $f'$. On $F_0$ the squared norm of $(1-P)f'=f'$
is bounded by the energy there by finite connectedness. Above $F_0$, Jensen's inequality bounds
$\|f'_b-(Pf')_b\|^2$ by the average of the squared differences to predecessors. After multiplication
by $h_b^2$ and summation these terms are bounded by a constant times the right hand side of
\eqref{real-energy}, since adjacent weights have ratio between $1/2$ and $2$ by \cite[(4)]{WW}.
Apply $(1-P)^{-1}$ to obtain \eqref{real-energy}.

It remains to verify \eqref{real-decay} for every starting level. By \cite[(4)--(6)]{WW} the
successive mass ratios are reciprocal branch derivatives before reversal, up to the factor two at a
double root. Reversal preserves these ratios, as does restriction to a component by biregularity.
For fixed fractional part of $d$, the proof in \cite[\S\S A.1--A.3]{WW} groups returns into blocks
of bounded length with expansion factor at least $1+\eta$, $\eta>0$, and with the weight in their
(50) bounded above and away from zero at block endpoints. In Case~1 of \S A.2 use $P_\varepsilon$
and count the uniformly expanding steps near the larger fixed point separately. In Case~2 the
endpoints lie in $[0,5/16]$, where the weight is positive. In Case~3 and in \S A.3 take consecutive
blocks in pairs. Apply \cite[(50)]{WW} between the first and last complete block endpoints in the
interval of levels in question. The changes of variable have derivatives bounded above and away from
zero. The incomplete blocks at the ends cost a bounded factor since each original derivative is at
least $1/2$. This gives \eqref{real-decay}.
\end{proof}

\begin{proof}[Proof of \eqref{real-graph-bound}]
Put $Y=x^0$ as in Lemma~\ref{real-prime}. Choose one original leaf $c_a$ at each
active row, let $z\in Z(B)$ be the sum of their units and write $P$ for its image in
$B^+$. The commutator $[P,Y]$ measures the variation of $y_{ab}$ along the bridges.
We first show that
\begin{equation}\label{real-commutator}
 \|[P,Y]\|_2^2\lesssim\mathcal E_S(Y).
\end{equation}

Apply \eqref{real-complement} with $z_0=z$ and $z_1=1-z$. Let $L$ denote the block
$(z\otimes\bar z)S$ viewed in $A\otimes\overline A$ via $zB\simeq A$ on both sides.
Since $\lambda E_A(za)=a$ for $a\in A$, we have $D_0=L$ and $D_1=1-L$.
Fixing the right input $z$ gives the same bounds by the second inequality of
\eqref{real-marginals}.
Consequently $1-S$ dominates $1-L$ on the $P,P$ corner and $L$ on each mixed corner.
These corners reduce $S$, and $[P,Y]=PY(1-P)-(1-P)YP$. With $T=(1-L)^{1/2}$ we obtain
\begin{equation}\label{real-corners}
 \mathcal E_S(Y)\geq\|P T(Y)P\|_2^2+\|L^{1/2}[P,Y]\|_2^2 .
\end{equation}

Since $T$ acts through $A\otimes\overline A$, $Z=T(Y)$ retains the block form
\eqref{real-scalar}, say with entries $z_{ab}\otimes1_{H_{ab}}$.
At each retained $b$, compression by $P$ in the unchanged plus copy of the original
output leaf $l_b$ retains $z_{ab}\otimes1_{K_{c_a l_b}}$ for every $a$. Hence
\[
 \|PZP\|_2^2\geq\frac{1}{\lambda\varsigma^+}
 \sum_a\sum_{b\in\mathcal F_j} h_b\dim K_{c_a l_b}\,\|z_{ab}\|_2^2\gtrsim\|Z\|_2^2
\]
by \eqref{real-rank} and $X_{ab}=2X^0_{ab}$. Here the entry norms use ordinary matrix
trace tensored with the trace of $Q$. Since $P$ commutes with $A$,
\[
 \|T[P,Y]\|_2^2=\|[P,Z]\|_2^2\leq\|Z\|_2^2\lesssim\|PZP\|_2^2 .
\]
Together with \eqref{real-corners} and $T^2+L=1$ this proves \eqref{real-commutator}.

In one copy at a bridge $D\subset\mathcal F_j$, the $(b,b')$ block of $[P,Y]$ for
fixed $a$ is
\[
 (y_{ab'}-y_{ab})\otimes U_{b c_a}U_{b' c_a}^* .
\]
Including the trace weight of this output, \eqref{real-bridge} and \eqref{real-estimates} give
\begin{equation}\label{real-bridge-weight}
 \frac{w_D}{\lambda\varsigma^+}\|U_{b c_a}U_{b' c_a}^*\|_{\HS}^2
 =\frac{w_D X^0_{ab}X^0_{ab'}}{\lambda\varsigma^+\ell_a X^0_{aD}}
 \asymp\frac{\Lambda}{\varsigma^+} h_a h_b h_{b'} .
\end{equation}
Choose each $\mathcal F_j$ large enough for Lemma~\ref{real-poincare}. Summing these
contributions to $\|[P,Y]\|_2^2$ and applying that lemma for each $a$, with
$h_bX_{ab}\asymp\Lambda h_a h_b^2$, gives
\[
 \frac{1}{\varsigma^+}\sum_a\sum_{b\in\mathcal F_j} h_b X_{ab}
        \|y_{ab}-y_a\|_2^2 \lesssim\|[P,Y]\|_2^2\lesssim\mathcal E_S(Y),
\]
where $y_a$ is the $h_b^2$-weighted mean over the retained rows. The left side is the
squared distance on these rows from $Y$ to the image of $(y_a)_a\in A\bt Q$.
Each $y_a$ is a contraction, so the omitted rows cost at most $\tr(1-p_j)$.
Now \eqref{real-scalar} and $\mathcal E_S(Y)^{1/2}\leq\mathcal E_S(x)^{1/2}+\|x-Y\|_2$
give \eqref{real-graph-bound}.
\end{proof}

\begin{proof}[Proof of Theorem~\ref{real-theorem}]
Set
\[
 b_\lambda=\min\{g_\lambda,\,\gamma/(2\lambda)\},
\]
where $g_\lambda$ is from \eqref{real-graph-bound} and $\gamma$ is from Lemma~\ref{real-exact}. For
$0<\beta<b_\lambda$ choose $\varphi\in(0,\pi/2)$ by \eqref{real-angle}. By Proposition~\ref{real-TL}
the inclusion constructed above has index $\lambda$ and standard invariant $\TL(\sqrt\lambda)$.

At the graph steps \eqref{real-bound} follows by homogeneity from \eqref{real-graph-bound}, since an
increment is orthogonal to $A\bt Q$. Every dihedral step following the chosen starting stage has its
modular predecessor, so Lemma~\ref{real-exact} gives \eqref{real-bound} at the exact steps.
Proposition~\ref{real-ultra} applies.

Take $Q_n=Q$ in \eqref{real-central}. We obtain $\mathcal X\cap\mathcal Y=\mathcal D$. Intersecting
with $(1\otimes Q)'$ gives
\[
 (M\bt Q)'\cap(N\bt Q)^\omega=1\otimes Q_\omega .
\]
On $(1\otimes Q)'$ the expectation onto $\mathcal D$ takes values in $1\otimes Q_\omega$ by
bimodularity. Hence for $x\in(N\bt Q)_\omega$ we have
\[
 \beta\|x-E_{1\otimes Q_\omega}(x)\|_2^2
 \leq \|x-E_{(M\bt Q)_\omega}(x)\|_2^2 .
\]
By $L^2$-density and Lemma~\ref{kernel}, the angle operator is bounded below by $\beta$ on the
orthogonal complement of its kernel. Conversely the sequences in \eqref{real-witness}, tensored with
$1$, give a unit vector in this complement and a vector in $(M\bt Q)_\omega$ at squared distance
$\beta$ from it. Indeed the first sequence is orthogonal even to $1\otimes Q^\omega$ since each of
its terms has trace zero. This proves equality. The assertion about stable isomorphism follows from
Proposition~\ref{stable}.
\end{proof}

\medskip
\subsection*{Acknowledgements.}
D. Bisch was supported in part by US Army Research Office
grant W911NF-23-1-0026. The views and conclusions contained in
this document are those of the authors and should not be interpreted
as representing the official policies, either expressed or implied, of
the Army Research Office or the U.S. Government. The
U.S. Government is authorized to reproduce and distribute reprints
for Government purposes notwithstanding any copyright notation herein.

\end{document}